\documentclass[11pt]{amsart}

\usepackage{amssymb,verbatim}
\usepackage{amsmath,amsfonts}
\usepackage[mathscr]{euscript}
\usepackage{amsthm}
\usepackage{url}
\usepackage{graphicx}
\usepackage{enumitem}
\usepackage[hypertexnames=false]{hyperref}
\hypersetup{colorlinks}
\IfFileExists{bbm.sty}{\usepackage{bbm}}{}
\usepackage{bm}
\usepackage{mathrsfs}
\usepackage{cancel}
\usepackage[colorinlistoftodos]{todonotes}
\usepackage{tikz}
\usetikzlibrary{matrix,arrows}

\RequirePackage{cleveref}
\usepackage{hypcap}
\hypersetup{colorlinks=true, citecolor=darkblue, linkcolor=darkblue}
\definecolor{darkblue}{rgb}{0.0,0,0.7}
\newcommand{\darkblue}{\color{darkblue}}

\definecolor{darkred}{rgb}{0.68,0,0}
\newcommand{\darkred}{\color{darkred}}

\definecolor{darkgreen}{rgb}{0,.38,0}

\definecolor{magenta}{rgb}{.51, 0, .51}
\newcommand{\magenta}{\color{magenta}}

\newcommand{\defn}[1]{\emph{\darkblue #1}}
\newcommand{\defna}[1]{\emph{\darkred #1}}
\newcommand{\defnb}[1]{\emph{\darkblue #1}}
\newcommand{\defnm}[1]{\emph{\magenta #1}}

\newcommand{\defng}[1]{\emph{#1}}

\setlist[enumerate]{
	label=\textnormal{({\roman*})},
	ref={\roman*}}

\makeatletter
\def\th@plain{%
	\thm@notefont{}
	\itshape 
}
\def\th@definition{%
	\thm@notefont{}
	\normalfont 
}
\makeatother

\newtheorem{thm}{Theorem}[section]
\newtheorem{lemma}[thm]{Lemma}

\newtheorem*{claim*}{Claim}

\newtheorem{prop}[thm]{Proposition}
\newtheorem{conj}[thm]{Conjecture}
\newtheorem{conv}[thm]{Convention}
\newtheorem{question}[thm]{Question}

\theoremstyle{definition}
\newtheorem{ex}[thm]{Example}
\newtheorem{rem}[thm]{Remark}
\newtheorem{definition}[thm]{Definition}

\numberwithin{figure}{section}
\numberwithin{equation}{section}

\def\zz{\mathbb Z}

\def\nn{\mathbb N}
\def\cc{\mathbb C}

\def\rr{\mathbb R}

\def\ov{\overline}

\def\sm{\smallsetminus}

\def\la{\lambda}
\def\ga{\gamma}

\def\de{\delta}

\def\al{\alpha}
\def\be{\beta}

\def\vp{\varphi}

\def\cP{\mathcal P}

\def\cQ{\mathcal Q}

\def\<{\langle}
\def\>{\rangle}

\def\y{ {\text {\rm y}  } }

\def\GL{ {\text {\rm GL} } }

\def\IT{ {\text {\rm IT} } }
\def\EF{ {\text {\rm EF} } }

\def\0{{\mathbf 0}}

\def\implies{\Rightarrow}

\def\.{\hskip.06cm}
\def\ts{\hskip.03cm}

\def\.{\hskip.06cm}
\def\ts{\hskip.03cm}

\def\xx{\textbf{\textit{x}}}

\DeclareMathOperator{\xb}{\xx}

\DeclareMathOperator{\fa}{\textnormal{a}}

\DeclareMathOperator{\fb}{\textnormal{b}}

\DeclareMathOperator{\fc}{\textnormal{c}}

\DeclareMathOperator{\fd}{\textnormal{d}}

\DeclareMathOperator{\fG}{\textnormal{G}}

\DeclareMathOperator{\fs}{\textnormal{s}}

\DeclareMathOperator{\tG}{\widetilde{\textnormal{G}}}

\usetikzlibrary{shapes.geometric}
\newcommand{\hLa}{\widehat{\Lambda}}                 
\newcommand{\dG}{\fG^{\ast}}                         
\newcommand{\Kd}{K^{\ast}}                           
\newcommand{\cGG}{\mathcal{G}}
\newcommand{\cAr}{\mathcal{A}}
\tikzset{
  rmbox/.style   ={draw,rounded corners=2pt,align=center,font=\small,inner sep=4pt,minimum height=9mm,text width=31mm},
  rmarr/.style   ={->,>=stealth,semithick},
  skepplus/.style ={circle,draw,fill=black,text=white,inner sep=0pt,minimum size=5.6mm},
  skepminus/.style={circle,draw,fill=white,text=black,inner sep=0pt,minimum size=5.6mm},
  skeplam/.style  ={->,>=stealth,thick},
  skepmu/.style   ={->,>=stealth,thick,densely dashed},
  skepnu/.style   ={->,>=stealth,thin},
}
\newcommand{\skeparray}[2]{%
  \foreach \skeprow [count=\skepj from 0] in {#2} {%
    \foreach \skepv [count=\skepi from 0] in \skeprow {%
      \pgfmathtruncatemacro{\skepparity}{mod(\skepi+\skepj+#1,2)}%
      \ifnum\skepparity=0
        \node[skepplus]  (g-\skepi-\skepj) at (\skepi,\skepj) {$\skepv$};
      \else
        \node[skepminus] (g-\skepi-\skepj) at (\skepi,\skepj) {$\skepv$};
      \fi
    }%
  }%
}
\newcommand{\tableauarray}[3]{%
\begin{tikzpicture}[x=5.4mm,y=5.4mm,font=\small,baseline=(current bounding box.center)]
  \foreach \tabi/\tabj in {#1} {\filldraw[fill=black!14,draw=black!50] (\tabj-1,-\tabi) rectangle (\tabj,1-\tabi);}
  \foreach \tabi/\tabj/\tabv in {#2} {\draw (\tabj-1,-\tabi) rectangle (\tabj,1-\tabi); \node at (\tabj-.5,.5-\tabi) {$\tabv$};}
  \node at (1,-4.8) {$Y$};
  \node at (4.5,-2) {$\longleftrightarrow$};
  \foreach \tabm/\tabh in {0/{m=0},1/1,2/2,3/3,4/4} {\node at (10.3+1.5*\tabm,.65) {$\tabh$};}
  \draw (7,.1)--(17.1,.1);
  \draw (9.1,1.2)--(9.1,-4);
  \foreach \tabrow [count=\tabi from 1] in {#3} {%
    \node at (8,.5-\tabi) {$i=\tabi$};
    \foreach \tabv [count=\tabm from 0] in \tabrow {\node at (10.3+1.5*\tabm,.5-\tabi) {$\tabv$};}%
  }
  \node at (13.3,-4.8) {$p$};
\end{tikzpicture}}

\hypersetup{urlcolor=darkblue,pdftitle={Convexity and Schur positivity}}

\title{Convexity  and   Schur positivity}

\author[Jike Liu]{Jike Liu}

\date{}

\begin{document}

\begin{abstract}
We prove a Schur positive generalization of the four functions theorem of
Halikias, Klartag and Slomka, for a family of operations on partitions indexed by
contractions of~$\zz$.  This gives a correlation inequality version of
Speyer's inequality, formerly the conjecture of Lam, Postnikov and Pylyavskyy. As special cases, we give a new proof of the Ahlswede--Daykin--Schur inequality
of Chan, Chen, Pak and Soskin and prove their conjectured Schur positive version of
the Klartag--Lehec inequality.
As an application, we prove that stable and dual stable Grothendieck polynomials
are $L$-log-concave in the Schur order.
The proof combines the scalar inequality of Halikias, Klartag and Slomka with Speyer's skeps for Littlewood--Richardson
coefficients.
\end{abstract}

\maketitle

\section{Introduction}

\subsection{Foreword}\label{ss:intro-foreword}
This paper is about connecting two different worlds.
Correlation inequalities come from the world of probabilistic combinatorics, where they serve as fundamental tools.
Among the most general of them is the \defng{four functions theorem} of Ahlswede and
Daykin, which contains the inequalities of Harris,
Kleitman, Fortuin--Kasteleyn--Ginibre and
Holley as special cases.
The theorem has a classic local-to-global form:
from an inequality between the values of four nonnegative functions at
pairs of points of a distributive lattice, one obtains an inequality between their sums.

Schur positivity belongs to a different world.
A symmetric function is Schur positive when it is the character of a
polynomial representation of the general linear group.
Schur positive inequalities for products of Schur functions have been proved by tools that are
specific to algebraic combinatorics and representation theory:
Kazhdan--Lusztig and Temperley--Lieb immanants,
the geometric Satake equivalence, and
new combinatorial models for the Littlewood--Richardson coefficients.

Two recent papers brought the two worlds into contact.
Chan, Chen, Pak and Soskin proved that the Ahlswede--Daykin four functions theorem
holds \emph{in the Schur order}: sums of functions over the lattice of
partitions are replaced by the corresponding sums of Schur functions, and the
conclusion is Schur positivity.
Earlier in the same year, Speyer proved a conjecture of Lam, Postnikov and Pylyavskyy,
by showing that the Littlewood--Richardson coefficients are governed by
\defng{$L$-convexity}, a notion from the discrete convex analysis of Murota.
Curiously, the four functions theorem itself enters his proof.

Both papers end with questions.
Speyer raises the possibility of a general theory of Schur $L$-log-concavity:
``The author thinks this is a lovely idea, but he has not carried it out''.
Chan, Chen, Pak and Soskin conjecture a Schur positive version of the
Klartag--Lehec inequality, a discrete form of the Brunn--Minkowski inequality.
Regarding Speyer's inequality, they write:
``Even better would be to obtain a four functions version of his inequality''.
More broadly, they ask for a discrete convex analysis ``in the style'' of the
four functions theorem, with the convexity conditions
as a roadmap.

\smallskip

In this paper we answer these questions with a single theorem (Theorem~\ref{t:main}).
The prototype is the theorem of Halikias, Klartag and Slomka, which unifies
the Ahlswede--Daykin and the Klartag--Lehec inequalities.
We prove that their theorem also holds in the Schur order, for a family of operations on partitions.
This family contains the join and meet, the rounded midpoints, and enough
other operations to recover Speyer's inequality in full.
The following results are new: the main theorem (Theorem~\ref{t:main});
its special case: Klartag–Lehec–Schur inequality (Theorem~\ref{t:KLS}), which was conjectured by Chan, Chen, Pak and Soskin;
and the $L$-log-concavity of the stable and dual stable Grothendieck polynomials in the Schur order
(Theorems~\ref{t:groth-speyer} and~\ref{t:dual-speyer}).
For the join and meet, the main theorem also helps us obtain a new proof of the Ahlswede--Daykin--Schur inequality (Theorem~\ref{t:ads}).

\smallskip

Let us emphasize what we see as the main point.
The hypothesis of Theorem~\ref{t:main} is a numerical inequality between four functions on partitions,
which involves no symmetric functions.  The conclusion is Schur positivity.
Thus, once the theorem is available, a Schur positive inequality can be proved by
a correlation argument of the kind that is routine in probabilistic combinatorics.
We illustrate this with the stable and dual stable Grothendieck polynomials
(Theorems~\ref{t:groth-speyer} and~\ref{t:dual-speyer}),
where the hypothesis is verified using
scalar Halikias--Klartag--Slomka inequality.
This suggests that the methods of probabilistic combinatorics have a wider role to play in
the study of Schur positivity than was previously apparent.

\medskip

\subsection{Three convexity properties}\label{ss:intro-motivation}

Throughout the paper, $\cP$ denotes the set of \defnb{integer partitions},
which is a set of vectors $\la=(\la_1,\la_2,\ldots)  \in \zz^\infty$ such that
\[\la_1 \ \geq \ \la_2 \ \geq \ \cdots \ \geq \ 0, \]
and such that $\la$ has finite support.
 That is, we write each
partition as a weakly decreasing sequence of nonnegative integers with a
tail of zeros. Let $\fs_\la=\fs_\la(\xb)$ be the Schur function in
infinitely many variables $\xb=(x_1,x_2,\ldots)$. We write $P \leqslant_{\fs} Q$ if the coefficient of
every $\fs_\nu$ in $(Q-P)$ is nonnegative, and say that $(Q-P)$ is
\defnb{Schur positive}.  Here $P$ and $Q$ are allowed to be infinite sums of Schur functions,
see~$\S$\ref{ss:proof-refined}.
All inequalities are in this stable sense
$(n=\infty)$. Sums, maxima, minima and rounding of partitions are taken coordinatewise.

\smallskip

In this paper, we discuss the following three convexity properties:
\begin{enumerate}
	\item \defnm{log-concavity};
	\item \defnm{log-supermodularity};
	\item \defnm{$L$-log-concavity}.
\end{enumerate}
For real-valued functions these are classical notions, see~\cite{Mur03}.
It is known that $L$-log-concavity $\implies$ log-supermodularity $\implies$ log-concavity.
For real-valued functions all three properties are in fact equivalent under a homogeneity assumption~\cite[Thm.~4.4]{Spe26}.
With values in symmetric functions and the order replaced by
the Schur order, this is no longer the case: for example, log-supermodularity
does not imply $L$-log-concavity~\cite[Ex.~4.20]{Spe26}.
Our motivation comes from the following three elegant results on Schur positivity,
which say that the function $\la \mapsto \fs_\la$ has each of the three properties.

\smallskip

The following result was originally a conjecture of Okounkov~\cite{Oko97}, and was proved by  Lam, Postnikov and
Pylyavskyy~\cite{LPP07}.

\smallskip

\begin{thm}[\textnormal{\defnb{Schur log-concavity}},  \textnormal{also \defnb{Okounkov inequality}} {\cite[Thms.~4 and~11]{LPP07}}]
\label{t:ok}
For all $\la,\mu\in\cP$,
\begin{equation}\tag{Oko}\label{e:ok}
 \fs_\la \, \fs_\mu  \quad \leqslant_{\fs} \quad
 \fs_{\left\lceil(\la+\mu)/2\right\rceil} \. \fs_{\left\lfloor(\la+\mu)/2\right\rfloor},
\end{equation}
where  $\lceil \cdot \rceil$ and $\lfloor \cdot \rfloor$ are defined coordinatewise.
\end{thm}

\smallskip

Lam--Postnikov--Pylyavskyy  proved Theorem~\ref{t:ok} as a consequence of the following more general inequality.

\smallskip

\begin{thm}[\textnormal{\defnb{Schur log-supermodularity}, also \defnb{Lam--Postnikov--Pylyavskyy (LPP) inequality}}, {\cite[Thm.~5]{LPP07}}]
\label{t:lpp}
For all $\la,\mu\in\cP$,
\begin{equation}\tag{LPP}\label{e:lpp}
 \fs_\la \. \fs_\mu \quad  \leqslant_{\fs} \quad 
 \fs_{\la\vee\mu} \. \fs_{\la\wedge\mu},
\end{equation}
where $\vee$ is the coordinatewise maximum operator, and  $\wedge$ is the coordinatewise minimum operator.
\end{thm}

\smallskip

In a recent breakthrough paper, Speyer~\cite{Spe26} generalizes Theorem~\ref{t:lpp} to \defnb{$L$-log-concavity}, defined as follows.
Let 
$\Pi(\la,\mu)$ consist of the partitions $\nu$ satisfying, for every
$1\le i<j<\infty$,
\begin{equation}\label{e:interval}
 \min\{\la_i-\la_j,\mu_i-\mu_j\}
 \ \le\ \nu_i-\nu_j\ \le\
 \max\{\la_i-\la_j,\mu_i-\mu_j\}.
\end{equation}
In particular, taking $j$ in the common zero tail gives
$\min\{\la_i,\mu_i\}\le\nu_i\le\max\{\la_i,\mu_i\}$ for every $i$.

\begin{thm}[\textnormal{\defnb{Schur $L$-log-concavity}, also \defnb{Speyer inequality}}, {\cite[Cor.~1]{Spe26}}]
\label{t:speyer}
Let $\la,\mu,\lambda',\mu'\in\cP$. If
$\la+\mu=\lambda'+\mu'$ and $\lambda',\, \mu' \in\Pi(\la,\mu)$, then
\begin{equation}\tag{Spe}\label{e:speyer}
 \fs_\la \. \fs_\mu \quad \leqslant_{\fs} \quad  \fs_{\lambda'} \. \fs_{\mu'}.
\end{equation}
\end{thm}

This is the stable form of Speyer's 2026 theorem on the conjecture of Lam,
Postnikov and Pylyavskyy, formulated by Dobrovolska and
Pylyavskyy~\cite[Conj.~1]{DP07}. 
Note that Theorem~\ref{t:speyer} $\Rightarrow$ Theorem~\ref{t:lpp} $\Rightarrow$ Theorem~\ref{t:ok}.

\medskip

\subsection{Four functions theorems}\label{ss:framework}

In this paper we develop  general frameworks to prove Schur positivity that are inspired by  methods in probability theory.
In particular, the three theorems presented above will follow as special consequences of these frameworks.

\smallskip

The following  is the first such framework.

\smallskip

\begin{thm}[\textnormal{\defna{Klartag--Lehec--Schur (KLS) inequality}}]
	\label{t:KLS}
	Suppose $\fa,\fb,\fc,\fd\colon\cP\to\rr_{\geq 0}$ satisfy
\[
\fa(\alpha) \. \fb(\beta)\ \le \fc\!\left(\left\lceil(\alpha+\beta)/2\right\rceil\right)\,
\fd\!\left(\left\lfloor(\al+\be)/2\right\rfloor\right)
\qquad \text{ for all } \  \al,\be\in\cP.
\]
	Then
	\begin{equation*}
		\biggl(\sum_{\al\in\cP}\fa(\al) \. \fs_\al\biggr)
		\biggl(\sum_{\al\in\cP}\fb(\al) \. \fs_\al\biggr)
		\ \leqslant_{\fs} \biggl(\sum_{\al\in\cP}\fc(\al) \. \fs_\al\biggr)
		\biggl(\sum_{\al\in\cP}\fd(\al) \. \fs_\alpha\biggr).	\end{equation*}
\end{thm}

\smallskip

Note that  Okounkov inequality (Theorem~\ref{t:ok}) is a special case of the KLS inequality (Theorem~\ref{t:KLS}),
by taking $\fa, \fb,\fc,\fd$ to be the indicator functions for $\lambda$, $\mu$, $\left\lceil(\la+\mu)/2\right\rceil$, $\left\lfloor(\la+\mu)/2\right\rfloor$, respectively.
This theorem is inspired by the \defnb{Klartag--Lehec inequality}~\cite[Thm.~1.4]{KL}, 
which is the same inequality but without Schur functions.

The inspiration for Theorem~\ref{t:KLS} comes from the following result of 
Chan, Chen, Pak and Soskin, who gave the  Schur positive form of
the four-functions theorem of Ahlswede and Daykin~\cite{AD78}.

\smallskip

\begin{thm}[\textnormal{\defnb{Ahlswede--Daykin--Schur inequality}}, {\cite[Thm.~1.6]{CCPS26}}]
\label{t:ads}
Suppose $\fa,\fb,\fc,\fd\colon\cP\to\rr_{\geq 0}$ satisfy
\[
 \fa(\al) \. \fb(\be)\ \le \fc(\al\vee\be) \. \fd(\al\wedge\be)
 \qquad \text{ for all } \ \al,\be\in\cP.
\]
Then
\begin{equation}\tag{ADS}\label{e:ads}
 \biggl(\sum_{\al\in\cP}\fa(\al) \. \fs_\al\biggr)
 \biggl(\sum_{\al\in\cP}\fb(\al) \. \fs_\al\biggr)
 \ \leqslant_{\fs} \biggl(\sum_{\al\in\cP}\fc(\al) \. \fs_\al\biggr)
 \biggl(\sum_{\al\in\cP}\fd(\al) \. \fs_\al\biggr).
\end{equation}
\end{thm}

\smallskip

Note that LPP inequality (Theorem~\ref{t:lpp}) is a special case of the ADS inequality (Theorem~\ref{t:ads}),
by taking $\fa, \fb,\fc,\fd$ to be the indicator functions for $\lambda$, $\mu$, $\lambda \vee \mu$, $\lambda\wedge \mu$, respectively.
Unlike the relationship between the Okounkov inequality (Theorem~\ref{t:ok}) and the LPP inequality (Theorem~\ref{t:lpp}),
note that the KLS inequality (Theorem~\ref{t:KLS}) 
does \emph{not} follow from ADS inequality (Theorem~\ref{t:ads}).

\smallskip

The next result is the \emph{main result} of this paper, which unifies both KLS inequality and ADS inequality.
Call $\vp\colon\zz\to\zz$ an \defnb{admissible contraction}
if $\vp(0)=0$ and, for all $r,t\in\zz$,
\begin{equation}\label{e:phi}
 |\vp(r)-\vp(t)|\le |r-t|,
 \qquad \vp(t)\equiv t\pmod 2.
\end{equation}
We define $T_\vp,U_\vp:\cP\times\cP \to \cP$ by
\begin{equation}\label{e:tu}
 \begin{aligned}
 T_\vp(\alpha,\beta)_i
    &=\tfrac12\bigl(\alpha_i+\be_i+\vp(\al_i-\be_i)\bigr),\\
 U_\vp(\alpha,\beta)_i
    &=\tfrac12\bigl(\al_i+\be_i-\vp(\al_i-\be_i)\bigr).
 \end{aligned}
\end{equation}
Note that both outputs are partitions, their
sum is $\al+\be$, and $\vp(0)=0$ preserves their common zero tail.

\begin{thm}[\textnormal{\defna{Halikias--Klartag--Slomka--Schur (HKSS) inequality}, \defnm{\textbf{main result}}}]\label{t:main}
Fix an admissible contraction $\vp$. Suppose that    $\fa,\fb,\fc,\fd\colon\cP\to\rr_{\geq 0}$ satisfy
\begin{equation}\label{e:hks-cond}
 \fa(\alpha) \. \fb(\beta)\ \le \ \fc\bigl(T_\vp(\alpha,\beta)\bigr)\,
 \fd\bigl(U_\vp(\al,\be)\bigr)
 \qquad \text{ for all } \ \al,\be\in\cP.
\end{equation}
Then
\begin{equation}\tag{HKSS}\label{e:hkss}
	\biggl(\.\sum_{\al\in\cP}\fa(\al) \. \fs_\al\biggr)
	\biggl(\.\sum_{\al\in\cP}\fb(\al) \. \fs_\al\biggr)
	\ \leqslant_{\fs} \ \biggl(\.\sum_{\al\in\cP}\fc(\al) \. \fs_\al\biggr)
	\biggl(\.\sum_{\al\in\cP}\fd(\al) \. \fs_\alpha\biggr).	\end{equation}
	\end{thm}

\smallskip

Note that the KLS inequality (Theorem~\ref{t:KLS}) follows from Theorem~\ref{t:main} by taking $\varphi$ to be the function $\varphi(t)=0$ if $t$ is even, and $\varphi(t)=1$ if $t$ is odd.
Also note that the ADS inequality (Theorem~\ref{t:ads}) follows from Theorem~\ref{t:main} by taking $\varphi$ to be the function $\varphi(t)=|t|$.
This theorem is inspired by the \defnb{Halikias--Klartag--Slomka inequality}~\cite[Thm~1.3]{HKS}, which is when Schur functions are removed from the conclusion of the theorem.

Note that Speyer inequality (Theorem~\ref{t:speyer}) follows from Theorem~\ref{t:main} in the following way.
Let $\lambda,\mu,\lambda',\mu'$ be as in Theorem~\ref{t:speyer}.
Then one can construct an admissible contraction $\varphi$ such that \. $T_{\varphi}(\lambda,\mu)=\lambda'$ \. and 
$U_{\varphi}(\lambda,\mu)=\mu'$.
Let $\fa,\fb,\fc,\fd$ be the indicator function on $\lambda,\mu,\lambda',\mu'$ respectively.
Then it can be shown that these functions satisfy the hypothesis of Theorem~\ref{t:main},
and Theorem~\ref{t:speyer} now immediately follows from Theorem~\ref{t:main}.

\begin{table}[htbp]
	\centering
	\begin{tikzpicture}[
		implication/.style={double equal sign distance,-implies,
			shorten <=2pt,shorten >=2pt}]
		\matrix (m) [matrix of nodes, nodes={font=\small,inner sep=2pt},
		column 1/.style={nodes={anchor=base west}},
		column sep=1.5em, row sep=2ex] {
			& \textbf{Inequalities for Schur functions} & \textbf{The general framework} \\
			Log-concavity         & Theorem~\ref{t:ok}     & Theorem~\ref{t:KLS}  \\
			Log-supermodularity   & Theorem~\ref{t:lpp}    & Theorem~\ref{t:ads}  \\
			$L$-log-concavity     & Theorem~\ref{t:speyer} & Theorem~\ref{t:main} \\
		};
		
		\draw[implication] (m-4-2) -- (m-3-2);
		\draw[implication] (m-3-2) -- (m-2-2);
		
		\draw[implication] (m-2-3) -- (m-2-2);
		\draw[implication] (m-3-3) -- (m-3-2);
		\draw[implication] (m-4-3) -- (m-4-2);
		
		\draw[implication] (m-4-3) -- (m-3-3);
		\draw[implication] (m-4-3.east) -- ++(1.8em,0) |- (m-2-3.east);
	\end{tikzpicture}
	\caption{Implications among the six theorems.}
	\label{tab:theorem-implications}
\end{table}

\medskip

\subsection{Stable Grothendieck polynomials}\label{ss:intro-groth}

Let $\fG_\la$ be the stable Grothendieck polynomial of straight
shape $\la$. As in~\cite{CCPS26}, write
\[
 \tG_\la(\xb)=(-1)^{|\la|}\fG_\la(-\xb),
\]
the sign-normalized Grothendieck polynomial.
Note that $\tG$ is itself a symmetric polynomial.
We now present three applications of the frameworks in Section~\ref{ss:framework} to Grothendieck polynomials.

\smallskip

\begin{thm}[\textnormal{\defnb{Grothendieck log-concavity}}
	{\cite[Cor.~9.5]{CCPS26}}]\label{t:groth-lc}
	For all $\la,\mu\in\cP$,
\begin{equation*}
	\tG_\la \, \tG_\mu  \quad \leqslant_{\fs} \quad
	\tG_{\left\lceil(\la+\mu)/2\right\rceil} \. \tG_{\left\lfloor(\la+\mu)/2\right\rfloor},
\end{equation*}
where  $\lceil \cdot \rceil$ and $\lfloor \cdot \rfloor$ are defined coordinatewise.
\end{thm}

\smallskip

Theorem~\ref{t:groth-lc} was proved by Chan--Chen--Pak--Soskin~\cite{CCPS26}
as an application of the ADS inequality~(Theorem~\ref{t:ads}).
In this paper it is a direct application of the KLS inequality~(Theorem~\ref{t:KLS}).

\smallskip

\begin{thm}[\textnormal{\defnb{Grothendieck log-supermodularity}, also \defnb{Mihalcea inequality}}
	{\cite[Thm.~1.8]{CCPS26}}]\label{t:groth-lsm}
	For all $\la,\mu\in\cP$,
	\begin{equation*}
		\tG_\la \. \tG_\mu \quad  \leqslant_{\fs} \quad 
		\tG_{\la\vee\mu} \. \tG_{\la\wedge\mu},
	\end{equation*}
	where $\vee$ is the coordinatewise maximum operator, and  $\wedge$ is the coordinatewise minimum operator.
\end{thm}

\smallskip

Theorem~\ref{t:groth-lsm} was a conjecture of Mihalcea, and was proved by Chan--Chen--Pak--Soskin~\cite{CCPS26}
as an application of the ADS inequality~(Theorem~\ref{t:ads}).

\smallskip

\begin{thm}[\textnormal{\defna{Grothendieck $L$-log-concavity}}]
	\label{t:groth-speyer}
	Let $\la,\mu,\lambda',\mu'\in\cP$. If
	$\la+\mu=\lambda'+\mu'$ and $\lambda',\, \mu' \in\Pi(\la,\mu)$, then
	\begin{equation}\label{e:groth-speyer}
		\tG_\la \. \tG_\mu \quad \leqslant_{\fs} \quad  \tG_{\lambda'} \. \tG_{\mu'}.
	\end{equation}
\end{thm}

\smallskip

Theorem~\ref{t:groth-speyer} is a \emph{new result} in this paper, and is proved as an application of the HKSS inequality~(Theorem~\ref{t:main}).
It contains both Theorem~\ref{t:groth-lc} and Theorem~\ref{t:groth-lsm} as special cases.
Taking the lowest degree terms in~\eqref{e:groth-speyer} gives the Speyer inequality~\eqref{e:speyer}.
In fact, we prove a four functions theorem for stable Grothendieck polynomials (Theorem~\ref{t:HKSG}),
which is a common generalization of Theorem~\ref{t:groth-speyer} and of the
ADG inequality in~\cite[Thm.~9.4]{CCPS26}.

\subsection{Dual stable Grothendieck polynomials}
Recall that the Schur functions are orthonormal with respect to the Hall inner product,
i.e.\ $\langle \fs_\la, \fs_\mu\rangle = \delta_{\la\mu}$\ts.
The \defnb{dual stable Grothendieck polynomials} $\dG_\la$ introduced by Lam and Pylyavskyy~\cite{LP07}
are dual to the stable Grothendieck polynomials with respect to this inner product:
\[
\langle \fG_\la, \dG_\mu\rangle \ = \ \delta_{\la\mu} \qquad \text{for all} \ \ \la,\mu\in\cP,
\]
see~\cite[Thm.~9.15]{LP07} and~$\S$\ref{ss:dual-def}.
Our approach applies to these polynomials as well, and gives the following result.

\smallskip

\begin{thm}[\textnormal{\defna{dual Grothendieck $L$-log-concavity}}]
	\label{t:dual-speyer}
	Let $\la,\mu,\lambda',\mu'\in\cP$. If
	$\la+\mu=\lambda'+\mu'$ and $\lambda',\, \mu' \in\Pi(\la,\mu)$, then
	\begin{equation}\label{e:dual-speyer}
		\dG_\la \. \dG_\mu \quad \leqslant_{\fs} \quad  \dG_{\lambda'} \. \dG_{\mu'}.
	\end{equation}
\end{thm}

\smallskip

For the join/meet and the rounded midpoints, Theorem~\ref{t:dual-speyer} was proved by Chan--Chen--Pak--Soskin~\cite{CCPS26}
as an application of the ADS inequality~(Theorem~\ref{t:ads}).

Let us emphasize that both Theorem~\ref{t:groth-speyer} and Theorem~\ref{t:dual-speyer} are
about Schur positivity.  For stable Grothendieck polynomials there is a finer notion,
of positivity in the basis $\{\tG_\nu\}$ itself.  In this stronger sense, the inequality in
Theorem~\ref{t:groth-lsm} was conjectured by Thomas and Yong~\cite[Conj.~9.2]{TY09},
and was recently proved by Guo, Kang, Liu and Xiong~\cite{GKLX26}.
We conjecture that Theorem~\ref{t:groth-speyer} also holds in this stronger sense,
see Conjecture~\ref{conj:Gpos}.

\medskip

\subsection{Proof ideas}\label{ss:intro-ideas}
\begin{figure}[!htb]
\centering
\begin{tikzpicture}[x=1cm,y=1cm]
 \node[rmbox] (HKS) at (0,0)      {HKS inequality\\ (Theorem~\ref{t:HKS})};
 \node[rmbox] (SK)  at (9.6,0)    {Skeps\\ (Proposition~\ref{p:skeps})};
 \node[rmbox] (REF) at (0,-1.45)   {Reflection lemma\\ (Lemma~\ref{l:reflection})};
 \node[rmbox] (T51) at (4.8,-1.45) {Refined inequality\\ (Theorem~\ref{t:refined})};
 \node[rmbox] (KER) at (0,-2.9)   {Kernel transfer\\ (Theorem~\ref{t:kernel})};
 \node[rmbox,very thick] (MAIN) at (4.8,-2.9) {Main result\\ (Theorem~\ref{t:main})};
 \node[rmbox] (SCH) at (9.6,-2.9) {Theorems~\ref{t:speyer},~\ref{t:KLS} and~\ref{t:ads}};
 \node[rmbox] (GRO) at (0,-4.35)   {Theorems~\ref{t:groth-lc}--\ref{t:dual-speyer}};
 \draw[rmarr] (HKS) -- (REF);
 \draw[rmarr] (REF) -- (T51);
 \draw[rmarr] (SK) |- (T51);
 \draw[rmarr] (T51) -- (MAIN);
 \draw[rmarr] (MAIN) -- (SCH);
 \draw[rmarr] (MAIN) -- (KER);
 \draw[rmarr] (HKS.west) -- ++(-0.6,0) |- (KER.west);
 \draw[rmarr] (KER) -- (GRO);
\end{tikzpicture}
\caption{The structure of the proofs.  An arrow means that a result is used in the proof of another.}
\label{fig:roadmap}
\end{figure}
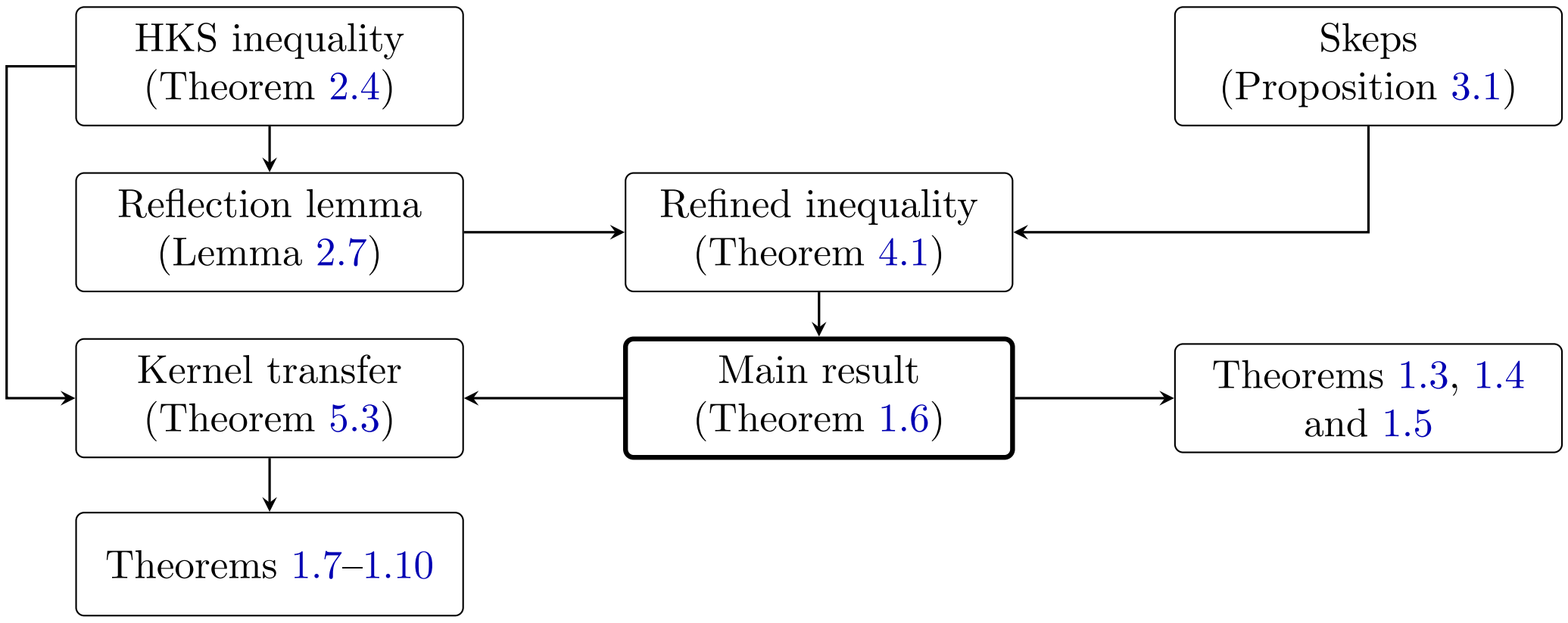

The proof of Theorem~\ref{t:main} has two ingredients, see Figure~\ref{fig:roadmap}.
On the one hand, the inequality of Halikias, Klartag and Slomka (Theorem~\ref{t:HKS}) is a four functions theorem for scalar functions on~$\zz^n$.
On the other hand, Speyer's skeps give a decomposition of the Littlewood--Richardson coefficients.
Namely, for fixed partitions $\nu$ and~$\pi$, we have
\[
c^\nu_{\al,\ts\pi-\al} \ = \ \sum_{\ga} \. q_\ga(\al),
\]
where each $q_\ga$ is $L$-log-concave, and symmetric under the reflection $\al \leftrightarrow \pi-\al$ (Proposition~\ref{p:skeps}).

The two ingredients are combined by the \defng{Reflection lemma} (Lemma~\ref{l:reflection}).
It turns the scalar inequality into an inequality between sums over the pairs $(\al,\be)$ with a fixed sum $\al+\be=\pi$,
weighted by a symmetric $L$-log-concave function.
Applied to each function~$q_\ga$ separately, it gives Theorem~\ref{t:main}, in the stronger form of Theorem~\ref{t:refined}.
For the applications to Grothendieck polynomials, the scalar inequality is used once more,
to transfer Theorem~\ref{t:main} from Schur functions to other families of symmetric functions (Theorem~\ref{t:kernel}).

\medskip

\subsection{Paper structure}\label{ss:intro-structure}
The next two sections present the two sides of the story.
In Section~\ref{s:four} we recall the Ahlswede--Daykin, Klartag--Lehec and Halikias--Klartag--Slomka inequalities,
establish the basic properties of admissible contractions,
and prove the Reflection lemma (Lemma~\ref{l:reflection}).
In Section~\ref{s:skeps} we recall Speyer's results on skeps in the form that we need (Proposition~\ref{p:skeps}),
and explain how they are related to discrete convex analysis.

Section~\ref{s:proof} contains the proof of the main result (Theorem~\ref{t:main}), in a stronger form
(Theorem~\ref{t:refined}).  We then deduce Theorems~\ref{t:speyer},~\ref{t:KLS} and~\ref{t:ads}.
In Section~\ref{s:groth} we state and prove the four functions theorem for stable Grothendieck polynomials (Theorem~\ref{t:HKSG}),
which implies Theorems~\ref{t:groth-lc},~\ref{t:groth-lsm} and~\ref{t:groth-speyer}.
The proof is given in a general framework, which transfers Theorem~\ref{t:main} from Schur functions
to other families of symmetric functions (Theorem~\ref{t:kernel}).
In Section~\ref{s:dual} we apply the same framework to dual stable Grothendieck polynomials, and prove Theorem~\ref{t:dual-speyer}.
We conclude with final remarks and open problems in Section~\ref{s:finrem}.

\bigskip

\section{Four functions theorems}\label{s:four}

This section presents the first side of our story, which originates from probabilistic combinatorics and convex geometry.
We recall three inequalities, in the order in which they were discovered. We then prove the lemma through which they
enter the proof of Theorem~\ref{t:main}.
All three inequalities have the same form: from the local assumption on the values of four functions to 
the conclusion on their sums.

\subsection{Ahlswede--Daykin inequality}\label{ss:four-AD}
Correlation inequalities go back to the work of Harris~\cite{Har60} on percolation and of Kleitman~\cite{Kle66} on families of sets.
The inequality of Fortuin, Kasteleyn and Ginibre~\cite{FKG71} from statistical physics,
and its extension by Holley~\cite{Hol74} made correlation inequalities into a standard tool, see~\cite[Ch.~6]{AS16}.
The following theorem of Ahlswede and Daykin contains all these inequalities, and has a short proof by induction.
Although it is usually stated for a finite distributive lattice, we state it for the lattice~$\zz^n$,
as in~\cite[Thm.~1.1]{HKS}.
For $x,y\in\zz^n$, the vectors $x\vee y$, $x\wedge y$, $\lceil (x+y)/2\rceil$ and $\lfloor (x+y)/2\rfloor$
are defined coordinatewise.

\smallskip

\begin{thm}[\textnormal{\defnb{Ahlswede--Daykin (AD) inequality}}, {\cite{AD78}}]\label{t:AD}
Suppose $f,g,h,k:\zz^n\to\rr_{\ge 0}$ satisfy
\[
f(x) \. g(y) \ \le \ h(x\vee y) \. k(x\wedge y) \qquad \text{for all} \ \ x,y\in\zz^n.
\]
Then
\begin{equation}\tag{AD}\label{e:AD}
\biggl(\.\sum_{x\in\zz^n} f(x)\biggr) \biggl(\.\sum_{x\in\zz^n} g(x)\biggr) \ \le \ \biggl(\.\sum_{x\in\zz^n} h(x)\biggr) \biggl(\.\sum_{x\in\zz^n} k(x)\biggr).
\end{equation}
\end{thm}

\smallskip

For $f=g=h=k$, the assumption says that the function~$f$ is log-supermodular.
The power of the theorem comes from that the choice of four functions are allowed to arbitrary.
This is how the theorem is used in this paper.

\smallskip

\subsection{Klartag--Lehec inequality}\label{ss:four-KL}
A second source for inequalities of this form is convex geometry.
The Brunn--Minkowski inequality and its functional form, the Pr\'ekopa--Leindler inequality, are among the central results
of the subject, see~\cite{Gar02}.
Klartag and Lehec~\cite{KL} found a discrete version of these inequalities.
Gozlan, Roberto, Samson and Tetali~\cite{GRST21} later gave a proof by optimal transport and suggested that
this inequality is connected with the Ahlswede--Daykin inequality. see~\cite[$\S$1]{HKS}.

\smallskip

\begin{thm}[\textnormal{\defnb{Klartag--Lehec (KL) inequality}}, {\cite[Thm.~1.4]{KL}, \cite[Thm.~1.2]{HKS}}]\label{t:KL}
Suppose $f,g,h,k:\zz^n\to\rr_{\ge 0}$ satisfy
\[
f(x) \. g(y) \ \le \ h\bigl(\lceil(x+y)/2\rceil\bigr) \. k\bigl(\lfloor(x+y)/2\rfloor\bigr) \qquad \text{for all} \ \ x,y\in\zz^n.
\]
Then
\begin{equation}\tag{KL}\label{e:KL}
\biggl(\.\sum_{x\in\zz^n} f(x)\biggr) \biggl(\.\sum_{x\in\zz^n} g(x)\biggr) \ \le \ \biggl(\.\sum_{x\in\zz^n} h(x)\biggr) \biggl(\.\sum_{x\in\zz^n} k(x)\biggr).
\end{equation}
\end{thm}

\smallskip

Let $A,B\subset\zz^n$ be finite sets.  Taking $f,g,h,k$ to be the indicator functions of the
sets $A$, $B$, $\lceil (A+B)/2\rceil$ and $\lfloor (A+B)/2\rfloor$, respectively, gives
\[
|A| \cdot |B| \ \le \ \bigl|\lceil (A+B)/2\rceil\bigr| \cdot \bigl|\lfloor (A+B)/2\rfloor\bigr|\ts.
\]
By a limiting argument, this implies the Brunn--Minkowski inequality for the volume of the set $\frac12(A+B)$,
where $A$ and~$B$ are now subsets of~$\rr^n$, see~\cite[$\S$1]{HKS}.

\smallskip

\subsection{Halikias--Klartag--Slomka inequality}\label{ss:four-HKS}
The two theorems above differ only in the pair of operations on~$\zz^n$ in the assumption.
In~\cite{HKS}, Halikias, Klartag and Slomka found a common generalization, with a short and elementary proof.
Their theorem covers a large class of operations.  We state it for the operations $T_\vp$ and~$U_\vp$ in the main theorem,
which is the only case we need.
Let $\vp$ be an admissible contraction, see~$\S$\ref{ss:framework}.
In the proofs we apply these operations not only to partitions, but to all integer vectors, same as in~\eqref{e:tu}:
for $x,y\in\zz^n$, let
\begin{equation}\label{e:tu-n}
T_\vp(x,y)_i \ := \ \tfrac12\bigl(x_i+y_i+\vp(x_i-y_i)\bigr), \qquad
U_\vp(x,y)_i \ := \ \tfrac12\bigl(x_i+y_i-\vp(x_i-y_i)\bigr), \qquad i\in[n].
\end{equation}
Here $[n]:=\{1,\ldots,n\}$.

\smallskip

\begin{ex}\label{ex:contractions}
Here are some examples of admissible contractions.

\smallskip

\noindent
(1) \ts Let $\vp(t):=|t|$.  Then $T_\vp(\al,\be)=\al\vee\be$ \ts and \ts $U_\vp(\al,\be)=\al\wedge\be$.

\smallskip

\noindent
(2) \ts Let $\vp(t):=0$ for $t$ even, and $\vp(t):=1$ for $t$ odd.  Then $T_\vp(\al,\be)=\lceil(\al+\be)/2\rceil$ \ts and \ts $U_\vp(\al,\be)=\lfloor(\al+\be)/2\rfloor$.

\smallskip

\noindent
(3) \ts Fix $0\le \theta\le 1$, and let $\vp_\theta(t):=2\ts\lfloor \theta \ts t\rfloor - t$.  Then
\[
T_{\vp_\theta}(\al,\be) \ = \ \lfloor \theta\ts \al + (1-\theta)\ts\be \rfloor \quad \text{and} \quad
U_{\vp_\theta}(\al,\be) \ = \ \lceil (1-\theta)\ts \al + \theta\ts\be \rceil.
\]

\smallskip

\end{ex}

\smallskip

\begin{thm}[\textnormal{\defnb{Halikias--Klartag--Slomka (HKS) inequality}}, {\cite[Thm.~1.3]{HKS}}]\label{t:HKS}
Let $\vp$ be an admissible contraction.
Suppose $f,g,h,k:\zz^n\to\rr_{\ge 0}$ satisfy
\[
f(x) \. g(y) \ \le \ h\bigl(T_\vp(x,y)\bigr) \. k\bigl(U_\vp(x,y)\bigr) \qquad \text{for all} \ \ x,y\in\zz^n.
\]
Then
\begin{equation}\tag{HKS}\label{e:HKS}
\biggl(\.\sum_{x\in\zz^n} f(x)\biggr) \biggl(\.\sum_{x\in\zz^n} g(x)\biggr) \ \le \ \biggl(\.\sum_{x\in\zz^n} h(x)\biggr) \biggl(\.\sum_{x\in\zz^n} k(x)\biggr).
\end{equation}
\end{thm}

\smallskip

By Example~\ref{ex:contractions}, the AD inequality (Theorem~\ref{t:AD}) and the KL inequality (Theorem~\ref{t:KL}) are
special cases of Theorem~\ref{t:HKS}.
Note this theorem will be the only analytic input of this paper.
It will be used three times: in the Reflection lemma below, in the Marginal lemma (Lemma~\ref{l:marginal}),
and in the Transfer lemma (Lemma~\ref{l:transfer}).

Let $\cP_n \subset \zz^n$ be the set of partitions with at most~$n$ parts,
i.e.\ the set of vectors $x=(x_1,\ldots,x_n)\in\zz^n$ such that $x_1\ge \ldots \ge x_n\ge 0$.
We identify $\la\in \cP_n$ with $(\la_1,\ldots,\la_n,0,0,\ldots)\in\cP$, so that
$\cP_1\subset \cP_2 \subset \ldots$ and $\cP=\bigcup_n \cP_n$.
For $x,y\in\zz^n$, we define $\Pi(x,y)$ as the set of vectors $z\in\zz^n$ such that, for all $i,j\in[n]$,
\begin{equation}\label{e:interval-n}
\aligned
& \min\{x_i-x_j,\ts y_i-y_j\} \, \le \, z_i-z_j \, \le \, \max\{x_i-x_j,\ts y_i-y_j\}, \\
& \min\{x_i,\ts y_i\} \, \le \, z_i \, \le \, \max\{x_i,\ts y_i\}.
\endaligned
\end{equation}
For convenience, we use the same notation as for $\Pi(\la,\mu)$ of partitions defined in~$\S$\ref{ss:intro-motivation}.
The two definitions do not conflict: since a partition has only finitely many nonzero parts,
for $x,y\in\cP_n$ the second inequality in~\eqref{e:interval-n} is the condition~\eqref{e:interval} with $j$ in the common zero tail.

\smallskip

\begin{figure}[htbp]
\centering
\begin{tikzpicture}[x=1.25cm,y=1.05cm,font=\small,
   ppt/.style={circle,fill=black,inner sep=0pt,minimum size=4pt},
   pop/.style={circle,draw=black!60,fill=white,inner sep=0pt,minimum size=4pt},
   pbig/.style={circle,fill=black,inner sep=0pt,minimum size=7.5pt},
   psq/.style={rectangle,fill=black,inner sep=0pt,minimum size=7pt},
   pdi/.style={diamond,fill=black,inner sep=0pt,minimum size=9pt},
   pseg/.style={semithick},
   pdseg/.style={thin,densely dashed,black!60}]
\begin{scope}
 \draw[pdseg] (3,1)--(0,1);
 \draw[pdseg] (2,0)--(1,2);
 \draw[pdseg] (2,2)--(1,0);
 \draw[pseg] (3,0)--(0,2);
 \draw[pseg] (3,2)--(0,0);
 \draw[pseg] (2,1)--(1,1);
 \foreach \x in {0,...,3} \foreach \y in {0,...,2} \node[ppt] at (\x,\y) {};
 \node[pbig] at (3,0) {};  \node[pbig] at (0,2) {};
 \node[psq]  at (3,2) {};  \node[psq]  at (0,0) {};
 \node[pdi]  at (2,1) {};  \node[pdi]  at (1,1) {};
 \node[below=4pt] at (3,0) {$\la=(7,1)$};
 \node[above=4pt] at (0,2) {$\mu=(4,3)$};
 \node[above=4pt] at (3,2) {$\la\vee\mu=(7,3)$};
 \node[below=4pt] at (0,0) {$\la\wedge\mu=(4,1)$};
 \node at (1.5,-1.25) {(a)};
\end{scope}
\begin{scope}[xshift=7.1cm]
 \draw[pdseg] (1,1)--(4,1);
 \draw[pdseg] (1,0)--(4,2);
 \draw[pdseg] (2,0)--(3,2);
 \draw[pdseg] (3,0)--(2,2);
 \draw[pseg] (0,0)--(5,2);
 \draw[pseg] (3,1)--(2,1);
 \foreach \x in {0,...,3} \node[ppt] at (\x,0) {};
 \foreach \x in {1,...,4} \node[ppt] at (\x,1) {};
 \foreach \x in {2,...,5} \node[ppt] at (\x,2) {};
 \foreach \p in {(4,0),(5,0),(0,1),(5,1),(0,2),(1,2)} \node[pop] at \p {};
 \node[pbig] at (0,0) {};  \node[pbig] at (5,2) {};
 \node[pdi]  at (3,1) {};  \node[pdi]  at (2,1) {};
 \node[below=4pt] at (0,0) {$\la=\la\wedge\mu=(3,1)$};
 \node[above=4pt] at (5,2) {$\mu=\la\vee\mu=(8,3)$};
 \node at (2.5,-1.25) {(b)};
\end{scope}
\end{tikzpicture}
\caption{The set $\Pi(\la,\mu)$ for partitions with two parts, drawn as points of the plane.
Filled points are the elements of $\Pi(\la,\mu)$; open points in~(b) are the other points of the rectangle with corners $\la$ and~$\mu$.
Each segment joins $T_\vp(\la,\mu)$ and $U_\vp(\la,\mu)$ for some~$\vp$: large dots are $\la$ and~$\mu$, squares are the join and the meet,
diamonds are the rounded midpoints, and dashed segments are the remaining pairs.}
\label{fig:Pi}
\end{figure}
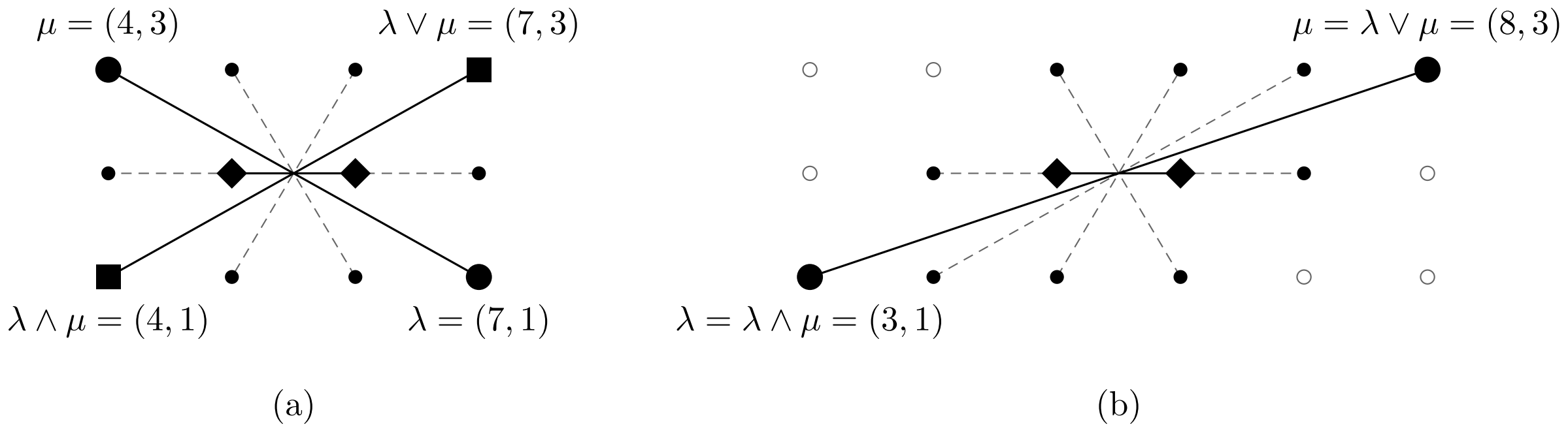

\begin{rem}\label{r:Pi}
Figure~\ref{fig:Pi} shows what the set $\Pi(\la,\mu)$ looks like, and how the pairs
$\bigl(T_\vp(\la,\mu),U_\vp(\la,\mu)\bigr)$ are placed inside it.
\end{rem}

\smallskip

The following lemma provides everything we need to know about the operations $T_\vp$ and~$U_\vp$.
Part~\eqref{i:TU-refl} is the symmetry behind the Reflection lemma.
Part~\eqref{i:TU-Pi} says that the operations never take a difference of coordinates outside of the range which it has in $x$ and in~$y$.

\smallskip

\begin{lemma}[{\rm basic properties}]\label{l:TU}
Let $\vp$ be an admissible contraction, let $x,y\in\zz^n$, and let $T:=T_\vp(x,y)$, $U:=U_\vp(x,y)$.  Then:
\begin{enumerate}
\item \label{i:TU-int} $T,U\in\zz^n$ \. and \. $T+U=x+y$,
\item \label{i:TU-refl} $T_\vp(\pi-y,\ts\pi-x) = \pi - U$ \. and \. $U_\vp(\pi-y,\ts\pi-x) = \pi - T$, \. for all $\pi\in\zz^n$,
\item \label{i:TU-Pi} $T,U\in\Pi(x,y)$.
\end{enumerate}
In particular, if $x$ and~$y$ are partitions, then so are $T$ and~$U$.
\end{lemma}

\begin{proof}
Note that $U_\vp=T_{-\vp}$\ts, and that $-\vp$ is also an admissible contraction.  Thus it suffices to prove the claims for~$T$.
Part~\eqref{i:TU-int} and part~\eqref{i:TU-refl} follow from the definition~\eqref{e:tu-n}.

For~\eqref{i:TU-Pi}, let $r:=x-y$.  Then
\[
T_i - T_j \ = \ \tfrac12\bigl((x_i-x_j)+(y_i-y_j)+\vp(r_i)-\vp(r_j)\bigr),
\]
and \ts $|\vp(r_i)-\vp(r_j)|\le |r_i-r_j| = |(x_i-x_j)-(y_i-y_j)|$ \ts by~\eqref{e:phi}.
Since $\frac12\bigl(a+b\pm|a-b|\bigr)$ are the maximum and the minimum of $a$ and~$b$, this proves the first inequality in~\eqref{e:interval-n}.
The second inequality is proved in the same way, since $\vp(0)=0$ and~\eqref{e:phi} give $|\vp(r_i)|\le |r_i|$.

Finally, if $x,y\in\cP_n$\ts, then $T\in\Pi(x,y)\subseteq\cP_n$\ts, as we noted above.
\end{proof}

\smallskip

Also, $T_\vp(0,0)=U_\vp(0,0)=0$.
On partitions the operations~\eqref{e:tu-n} do not depend on~$n$, and coincide with the operations in~\eqref{e:tu}.

\smallskip

\subsection{Reflection lemma}\label{ss:four-reflection}
All three theorems above compare products of two sums.
In the Schur order this is not quite what is needed.
The coefficient of $\fs_\nu$ in a product of two sums of Schur functions is a single sum over pairs of partitions.
The pairs of partitions are tied together by the Littlewood--Richardson coefficient, see~\eqref{e:proof-coeff} below.
The following lemma acts as the interface between the two settings.
It converts the HKS inequality into an inequality between sums over the pairs $(x,y)$ with a fixed sum $x+y=\pi$,
together with a weight~$q$.
The assumptions~\eqref{e:refl-2} and~\eqref{e:refl-3} on the weight are precisely the two properties
which are provided by skeps, see Proposition~\ref{p:skeps} in the next section.
For a fixed $\pi\in\zz^n$, we write \ts $\ov x:=\pi-x$.

\smallskip

\begin{lemma}[{\rm Reflection lemma}]\label{l:reflection}
Let $\vp$ be an admissible contraction, and let $\pi\in\zz^n$.
Suppose $A,B,C,D,q:\zz^n\to\rr_{\ge 0}$ are functions such that for all $x,y\in\zz^n$ we have:
\begin{align}
& A(x) \. B(y) \ \le \ C\bigl(T_\vp(x,y)\bigr) \. D\bigl(U_\vp(x,y)\bigr), \label{e:refl-1}\\
& q(x) \. q(y) \ \le \ q\bigl(T_\vp(x,y)\bigr) \. q\bigl(U_\vp(x,y)\bigr), \label{e:refl-2}\\
& q(\ov x) \. = \. q(x) \quad \text{whenever} \quad A(x)\. B(\ov x) \ne 0 \ \ \text{or} \ \ C(x)\. D(\ov x) \ne 0. \label{e:refl-3}
\end{align}
Suppose also that both sums below are finite.  Then
\begin{equation}\label{e:refl}
\sum_{x\in\zz^n} \. A(x) \. B(\ov x) \. q(x) \ \ \le \ \sum_{x\in\zz^n} \. C(x) \. D(\ov x) \. q(x).
\end{equation}
\end{lemma}

\smallskip

The idea of the proof is to write the \emph{square} of each side of~\eqref{e:refl} as a product of two sums,
using the symmetry~\eqref{e:refl-3}. Then apply the HKS inequality to these products.

\begin{proof}
Define $f,g,h,k:\zz^n\to\rr_{\ge 0}$ by
\[
\aligned
f(x) \ & := \ A(x) \. B(\ov x) \. q(x), & \qquad g(x) \ & := \ A(\ov x) \. B(x) \. q(x), \\
h(x) \ & := \ C(x) \. D(\ov x) \. q(x), & \qquad k(x) \ & := \ C(\ov x) \. D(x) \. q(x).
\endaligned
\]
The substitution $x\mapsto\ov x$ and the symmetry~\eqref{e:refl-3} give
\[
\sum_{x\in\zz^n} g(x) \ = \ \sum_{x\in\zz^n} A(x) \. B(\ov x) \. q(\ov x) \ = \ \sum_{x\in\zz^n} f(x),
\]
and similarly \ts $\sum_x k(x)=\sum_x h(x)$.
Now fix $x,y\in\zz^n$ and let $T:=T_\vp(x,y)$, $U:=U_\vp(x,y)$.
By Lemma~\ref{l:TU}\eqref{i:TU-refl}, we have \ts $T_\vp(\ov y,\ov x)=\ov U$ \ts and \ts $U_\vp(\ov y,\ov x)=\ov T$.
We regroup the four factors of $f(x)\ts g(y)$ which involve $A$ and~$B$,
apply~\eqref{e:refl-1} to the pair $(x,y)$ and $(\ov y,\ov x)$, and then apply~\eqref{e:refl-2}:
\[
\aligned
f(x) \. g(y) \ & = \ \bigl[A(x) \. B(y)\bigr] \cdot \bigl[A(\ov y) \. B(\ov x)\bigr] \cdot q(x) \. q(y) \\
& \le \ \bigl[C(T) \. D(U)\bigr] \cdot \bigl[C(\ov U) \. D(\ov T)\bigr] \cdot q(T) \. q(U) \ = \ h(T) \. k(U).
\endaligned
\]
By the HKS inequality (Theorem~\ref{t:HKS}), we have:
\[
\biggl(\.\sum_{x\in\zz^n} f(x)\biggr)^2 \ = \ \biggl(\.\sum_{x\in\zz^n} f(x)\biggr) \biggl(\.\sum_{x\in\zz^n} g(x)\biggr) \ \le \
\biggl(\.\sum_{x\in\zz^n} h(x)\biggr) \biggl(\.\sum_{x\in\zz^n} k(x)\biggr) \ = \ \biggl(\.\sum_{x\in\zz^n} h(x)\biggr)^2.
\]
Since both sums are finite and nonnegative, taking the square root gives~\eqref{e:refl}.
\end{proof}

\smallskip

\bigskip

\section{Skeps}\label{s:skeps}

This section presents the second ingredient of our story, which comes from algebraic combinatorics.
In~\cite{Spe26}, Speyer introduced a new combinatorial model for the Littlewood--Richardson coefficients,
which he called \emph{skeps}, and used it to prove Theorem~\ref{t:speyer}.
We first state what we need from this model (Proposition~\ref{p:skeps}).
We then describe skeps, in a form adapted to our purposes, and explain where the proposition comes from.

We use $\nn=\{0,1,2,\ldots\}$.
For a partition $\la$, we write $|\la|:=\la_1+\la_2+\ldots$ for its \defn{size},
and $\ell(\la)$ for its \defn{length}, which is the number of nonzero parts.
We write $\mu\subseteq \la$ if $\mu_i\le \la_i$ for all $i\ge 1$.
Let $\Lambda$ be the ring of symmetric functions in the variables $\xb=(x_1,x_2,\ldots)$, with real coefficients.
The Schur functions $\{\fs_\la\,:\,\la\in\cP\}$ form a linear basis of~$\Lambda$.
The \defn{Littlewood--Richardson coefficients} $c^\nu_{\la\mu}\in\nn$ are defined by
\[
\fs_\la \. \fs_\mu \ = \ \sum_{\nu\in\cP} \. c^{\nu}_{\la\mu} \, \fs_\nu\,.
\]
We recall that $c^\nu_{\la\mu}=c^\nu_{\mu\la}$\ts, and that $c^\nu_{\la\mu}=0$ unless $|\nu|=|\la|+|\mu|$ and $\la,\mu\subseteq\nu$.

Throughout the section, $n\ge 1$ is fixed and all partitions are in~$\cP_n$\ts.
For $\pi\in\cP_n$\ts, let \ts $\cP(\pi):=\{\ts x\in\cP_n \, : \, \pi-x\in\cP_n\ts\}$.
If $x,y\in\cP(\pi)$ and $\vp$ is an admissible contraction, then $T_\vp(x,y)$ and $U_\vp(x,y)$ are also in~$\cP(\pi)$,
by Lemma~\ref{l:TU} and the identity \ts $\pi-T_\vp(x,y)=U_\vp(\pi-y,\pi-x)$.

\smallskip

\begin{prop}[{\rm Speyer~\cite{Spe26}}]\label{p:skeps}
Let $\pi,\nu\in\cP_n$\ts.  Then there is a finite set $\cGG=\cGG(\pi,\nu)$, and
functions \ts $q_\ga:\cP(\pi)\to\nn$, $\ga\in\cGG$, such that for all $x,y\in\cP(\pi)$, all $\ga\in\cGG$, and every admissible contraction~$\vp$, we have:
\begin{enumerate}
\item \label{i:skep-sum} \ $c^\nu_{x,\ts\pi-x} \ = \ \sum_{\ga\in\cGG} \. q_\ga(x)$,
\item \label{i:skep-sym} \ $q_\ga(\pi-x) \ = \ q_\ga(x)$,
\item \label{i:skep-L} \ $q_\ga(x) \. q_\ga(y) \ \le \ q_\ga\bigl(T_\vp(x,y)\bigr) \. q_\ga\bigl(U_\vp(x,y)\bigr)$.
\end{enumerate}
\end{prop}

\smallskip

In other words, for a fixed sum $\la+\mu=\pi$, the Littlewood--Richardson coefficient $c^\nu_{\la\mu}$ is a sum of finitely many functions of~$\la$,
which we call \emph{slices}.  Each slice is symmetric under the reflection $x\mapsto\pi-x$, and is $L$-log-concave.
Note these are exactly the assumptions~\eqref{e:refl-3} and~\eqref{e:refl-2} on the weight in the Reflection lemma (Lemma~\ref{l:reflection}).
The reader who is willing to accept Proposition~\ref{p:skeps} can go directly to the proof of the main theorem
in Section~\ref{s:proof}.
For the rest of this section, we later use only the Marginal lemma (Lemma~\ref{l:marginal}),
in Sections~\ref{s:groth} and~\ref{s:dual}.

\smallskip

\subsection{Skeps}\label{ss:skeps-model}
\begin{figure}[htbp]
\centering
\begin{tikzpicture}[scale=1.25,font=\small,
    lab/.style={font=\footnotesize,inner sep=1pt}]
  \begin{scope}
    \skeparray{3}{{6,4,3,0},{6,5,3},{6,5},{6}}
    \draw[skeplam] (g-3-0)--(g-2-0) node[midway,below=8pt,lab] {$\la_1=3$};
    \draw[skepmu]  (g-2-0)--(g-1-0) node[midway,below=8pt,lab] {$\mu_1=1$};
    \draw[skeplam] (g-1-0)--(g-0-0) node[midway,below=8pt,lab] {$\la_2=2$};
    \draw[skepmu]  (g-0-0)--(g-0-1) node[midway,left=5pt,lab]  {$\mu_2=0$};
    \draw[skeplam] (g-0-1)--(g-0-2) node[midway,left=5pt,lab]  {$\la_3=0$};
    \draw[skepmu]  (g-0-2)--(g-0-3) node[midway,left=5pt,lab]  {$\mu_3=0$};
    \draw[skepnu]  (g-3-0)--(g-2-1) node[midway,above right=1pt,lab] {$\nu_1=3$};
    \draw[skepnu]  (g-2-1)--(g-1-2) node[midway,above right=1pt,lab] {$\nu_2=2$};
    \draw[skepnu]  (g-1-2)--(g-0-3) node[midway,above right=1pt,lab] {$\nu_3=1$};
    \node at (1.5,-0.85) {(a) \ $\la=(3,2,0)$, \ $\mu=(1,0,0)$};
  \end{scope}
  \begin{scope}[xshift=5.6cm]
    \skeparray{3}{{5,4,2,0},{6,x,3},{6,5},{6}}
    \draw[skeplam] (g-3-0)--(g-2-0) node[midway,below=8pt,lab] {$\la_1=2$};
    \draw[skepmu]  (g-2-0)--(g-1-0) node[midway,below=8pt,lab] {$\mu_1=2$};
    \draw[skeplam] (g-1-0)--(g-0-0) node[midway,below=8pt,lab] {$\la_2=1$};
    \draw[skepmu]  (g-0-0)--(g-0-1) node[midway,left=5pt,lab]  {$\mu_2=1$};
    \draw[skeplam] (g-0-1)--(g-0-2) node[midway,left=5pt,lab]  {$\la_3=0$};
    \draw[skepmu]  (g-0-2)--(g-0-3) node[midway,left=5pt,lab]  {$\mu_3=0$};
    \draw[skepnu]  (g-3-0)--(g-2-1) node[midway,above right=1pt,lab] {$\nu_1=3$};
    \draw[skepnu]  (g-2-1)--(g-1-2) node[midway,above right=1pt,lab] {$\nu_2=2$};
    \draw[skepnu]  (g-1-2)--(g-0-3) node[midway,above right=1pt,lab] {$\nu_3=1$};
    \node at (1.5,-0.85) {(b) \ $\la=\mu=(2,1,0)$, \ $x\in\{4,5\}$};
  \end{scope}
\end{tikzpicture}
\caption{The example shows skeps for $n=3$, where $\nu=(3,2,1)$ and $\la+\mu=(4,2,0)$.
Arrows are labeled by the increase of~$w$ along them, with the parts of~$\nu$ on the hypotenuse,
and the parts of $\la$ (solid) and~$\mu$ (dashed) on the other two sides.}
\label{fig:skep}
\end{figure}
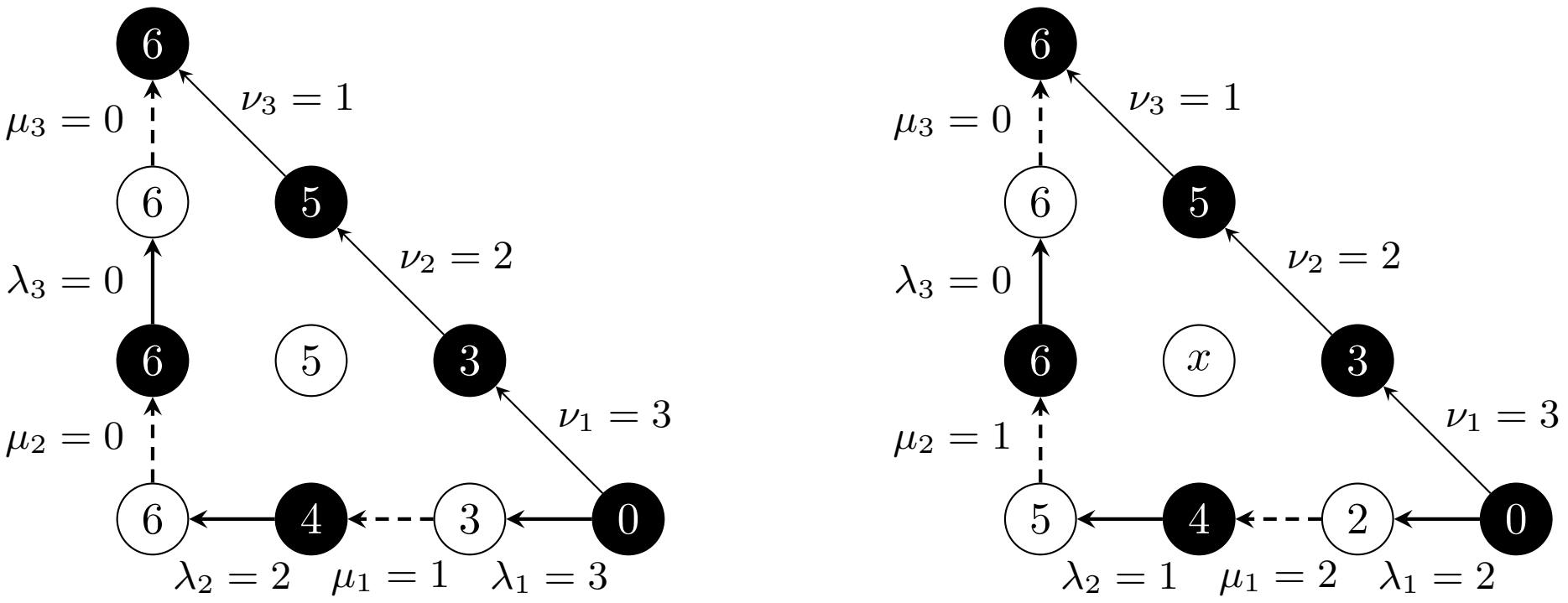

Let \ts $\Delta_n:=\{(i,j)\in\nn^2\,:\,i+j\le n\}$, drawn as a triangle as in Figure~\ref{fig:skep}.
For an integer array $w=(w_u)_{u\in\Delta_n}$ and a point $u\in\Delta_n$\ts, let
\ts $a_u := w_u - w_{u+(1,1)}$ \ts and \ts $b_u := w_u - w_{u+(1,-1)}$ \ts
be the differences of~$w$ along the two diagonals through~$u$, whenever both points are in~$\Delta_n$\ts.

\smallskip

\begin{definition}\label{d:skep}
A \defnb{skep} is an integer array $w$ on~$\Delta_n$ such that
\begin{itemize}
\item[(S1)] $a_u \. \le \. a_{u+(1,0)}$ \ and \ $a_u \. \le \. a_{u+(0,1)}$\ts,
\item[(S2)] $b_u \. \le \. b_{u+(1,0)}$ \ and \ $b_u \. \le \. b_{u-(0,1)}$\ts,
\item[(S3)] $a_{(0,0)} \. \ge \. 0$,
\end{itemize}
for all $u\in\Delta_n$ where the differences can be defined.
A skep~$w$ is said to have \emph{boundary} $(\la,\mu,\nu)$ if \ts $w_{(n,0)}=0$, the increments of~$w$ along the hypotenuse from $(n,0)$ to $(0,n)$ are
$\nu_1,\ldots,\nu_n$, and its increments along the other two sides, from $(n,0)$ to $(0,0)$ and then to $(0,n)$, are
$\la_1,\mu_1,\la_2,\mu_2,\ldots,\allowbreak\la_n,\mu_n$.
\end{definition}

\smallskip

\begin{thm}[{\rm Speyer~\cite[Thm.~3.16]{Spe26}}]\label{t:skep-LR}
For all $\la,\mu,\nu\in\cP_n$\ts, the Littlewood--Richardson coefficient $c^\nu_{\la\mu}$ is equal to the number of skeps
with boundary $(\la,\mu,\nu)$.
\end{thm}

\smallskip

Skeps are obtained from the \emph{hives} of Knutson and Tao~\cite{KT99} by the octahedron recurrence~\cite{HK06}.
In a hive, the parts of~$\la$ and the parts of~$\mu$ are read along different sides of the triangle.
In a skep, the parts $\la_i$ and~$\mu_i$ are next to each other, which makes skeps suitable for the study of pairs $(\la,\mu)$ with a fixed sum,
see Figure~\ref{fig:skep}.

In Figure~\ref{fig:skep}, all entries except $w_{(1,1)}$ are determined by the boundary.
In~(a), the conditions (S1)--(S3) give $w_{(1,1)}=5$, so that $c^{\nu}_{\la\mu}=1$.
In~(b), there are two choices $x\in\{4,5\}$ for this entry, so that $c^{\nu}_{\la\mu}=2$.

\smallskip

\subsection{Slices}\label{ss:skeps-halves}
Color the points of the triangle in a checkerboard pattern:
let $\Delta_n^+$ be the set of points $(i,j)\in\Delta_n$ with $i+j\equiv n \pmod 2$, and let $\Delta_n^-:=\Delta_n\sm\Delta_n^+$\ts.
For an array~$w$ on~$\Delta_n$\ts, denote by $\ga$ and~$\de$ its restrictions to $\Delta_n^+$ and~$\Delta_n^-$\ts, respectively.
We write $w=(\ga,\de)$, and call $\ga$ and~$\de$ the two \emph{halves} of~$w$.

For $\pi,\nu\in\cP_n$\ts, let $\cGG(\pi,\nu)$ be the set of arrays~$\ga$ on~$\Delta_n^+$ which are halves of skeps with
boundary $(x,\pi-x,\nu)$, for some $x\in\cP(\pi)$.  This set is finite by Theorem~\ref{t:skep-LR}.
For $\ga\in\cGG(\pi,\nu)$ and $x\in\cP(\pi)$, let
\[
q_\ga(x) \ := \ \text{the number of arrays~$\de$ on~$\Delta_n^-$ such that $(\ga,\de)$ is a skep with boundary $(x,\pi-x,\nu)$.}
\]
Grouping the skeps with boundary $(x,\pi-x,\nu)$ according to the half~$\ga$, we obtain Proposition~\ref{p:skeps}\eqref{i:skep-sum}
from Theorem~\ref{t:skep-LR}, see~\cite[Cor.~3.17]{Spe26}.

Note that the points of the hypotenuse, and every second point of the other two sides, are in~$\Delta_n^+$\ts.
Thus the half~$\ga$ of a skep determines $\nu$ and the sum~$\pi$, while the way $\pi$ is split into $x$ and $\pi-x$ is recorded by the half~$\de$.

\smallskip

\subsection{\texorpdfstring{$L$}{L}-convexity and symmetry}\label{ss:skeps-L}
It remains to explain the properties~\eqref{i:skep-L} and~\eqref{i:skep-sym} of the slices.  They have different origins.
The first one comes from discrete convex analysis.
Let $I$ be a finite set.  Following~\cite[Ch.~5]{Mur03}, a set $\cQ\subseteq\zz^{I}$ is called \defnb{$L$-convex} if it is defined by a system of inequalities
of the form
\begin{equation}\label{e:L-convex}
p_u \. - \. p_v \ \le \ c\ts, \qquad u,v\in I, \ \ c\in\zz\ts.
\end{equation}

\smallskip

\begin{lemma}[{\rm Marginal lemma, Speyer~\cite[Thm.~5.1]{Spe26}}]\label{l:marginal}
Let $\cQ\subseteq\zz^I$ be an $L$-convex set, and let $B\subseteq I$.
For $x\in\zz^B$, denote by $E_\cQ(x)$ the number of points $p\in\cQ$ such that $p_u=x_u$ for all $u\in B$,
and suppose that $E_\cQ(x)<\infty$ for all $x\in\zz^B$.
Then, for every admissible contraction~$\vp$ and all $x,y\in\zz^B$, we have:
\begin{equation}\label{e:marginal}
E_\cQ(x) \. E_\cQ(y) \ \le \ E_\cQ\bigl(T_\vp(x,y)\bigr) \. E_\cQ\bigl(U_\vp(x,y)\bigr).
\end{equation}
\end{lemma}

\smallskip

We can now explain the remaining two parts of Proposition~\ref{p:skeps}.

\smallskip

\noindent
{\it Part~\eqref{i:skep-L}} is~\cite[Thm.~6.1]{Spe26}.
Two neighbors on a diagonal of~$\Delta_n$ have the same color, and a step to the side changes the color.
Thus each inequality in (S1) and~(S2) compares a difference of~$\ga$ with a difference of~$\de$.
Therefore, for a fixed~$\ga$, the halves~$\de$ such that $(\ga,\de)$ is a skep form an $L$-convex set,
and the partition~$x$ is given, up to a translation, by some of the coordinates of~$\de$.
So this part is an instance of the Marginal lemma.

\smallskip

\noindent
{\it Part~\eqref{i:skep-sym}} is~\cite[Thm.~3.19]{Spe26}.
It refines the symmetry $c^\nu_{\la\mu}=c^\nu_{\mu\la}$ of the Littlewood--Richardson coefficients, and comes from the octahedron recurrence:
one step of the recurrence keeps the half~$\ga$ of a skep in place and replaces the half~$\de$,
which gives a bijection between the skeps counted by $q_\ga(x)$ and by $q_\ga(\pi-x)$.

\smallskip

\begin{rem}\label{r:prekopa}
The Marginal lemma can be viewed as a discrete analogue of a classical theorem of Pr\'ekopa~\cite{Pre73} in convex geometry:
the marginals of a log-concave function on~$\rr^{M+N}$ are log-concave functions on~$\rr^M$.
The latter can be proved via the \defng{Pr\'ekopa--Leindler inequality}~\cite{Lei72,Pre73}, see e.g.~\cite{Gar02}.
In the discrete setting, this role is played by Ahlswede--Daykin four functions theorem.
We refer to~\cite[$\S$5]{Spe26} for the details.
\end{rem}

\smallskip

\begin{rem}\label{r:double}
Finally, let us emphasize the double nature of skeps.
On the one hand, they compute the Littlewood--Richardson coefficients, i.e.\ the structure constants of the ring of
symmetric functions in the basis of Schur functions.
On the other hand, for a fixed half~$\ga$, the other halves form an $L$-convex set, which is a basic object of discrete convex analysis.
The symmetry of the slices comes from the former property, and their $L$-log-concavity from the latter.
This is what allows us to apply the inequalities in Section~\ref{s:four} to Schur positivity.
In fact, the natural convexity hidden within these algebraic combinatorial objects is the key to the proof
of the main theorem, see also~$\S$\ref{ss:finrem-Gpos}.
\end{rem}

\bigskip

\section{Proof of the main theorem}\label{s:proof}

Since both sides of the story are now in place: the Reflection lemma (Lemma~\ref{l:reflection}) on one side,
and the properties of skeps (Proposition~\ref{p:skeps}) on the other.
In this section we put them together.

\subsection{Refined inequality}\label{ss:proof-refined}
We can consider more generally for the sum to be infinite in Theorem~\ref{t:main}, so we need a completion. 
Let $\hLa$ be the set of formal sums $P=\sum_{\nu\in\cP} p_\nu \ts \fs_\nu$ with $p_\nu\in\rr$.
The product of $P$ and $Q=\sum_{\nu} q_\nu \ts \fs_\nu$ is the formal sum in which the coefficient of~$\fs_\nu$ is \ts
$\sum_{\la,\ts\mu} \ts p_\la \ts q_\mu \ts c^\nu_{\la\mu}$\ts. (this sum is finite for every~$\nu$).
We write $P\leqslant_{\fs}Q$ if $p_\nu\le q_\nu$ for all $\nu\in\cP$.
All symmetric functions in this paper are viewed as elements of~$\hLa$.

Let $\fa,\fb,\fc,\fd$ be as in Theorem~\ref{t:main}, and fix $\nu\in\cP$.
By the definition of the product in~$\hLa$, the coefficient of $\fs_\nu$ on the left-hand side of~\eqref{e:hkss} is equal to
\begin{equation}\label{e:proof-coeff}
\sum_{\al,\ts\be\ts\in\ts\cP} \. \fa(\al) \. \fb(\be) \, c^\nu_{\al\be} \ \ = \ \sum_{\pi\in\cP} \ \sum_{\al+\be\ts=\ts\pi} \. \fa(\al) \. \fb(\be) \, c^\nu_{\al\be}\,,
\end{equation}
where only partitions $\pi$ of size~$|\nu|$ contribute.  The same holds for the right-hand side of~\eqref{e:hkss}, with $\fc,\fd$ in place of $\fa,\fb$.
The operations $T_\vp$ and $U_\vp$ preserve the sum of the two partitions.
It is therefore natural to compare the two sides for each~$\pi$ separately.
This turns out to be possible, and gives the following stronger version of Theorem~\ref{t:main}.

\smallskip

\begin{thm}[\textnormal{\defna{refined HKSS inequality}}]\label{t:refined}
Let $\vp$ be an admissible contraction, and suppose that the functions $\fa,\fb,\fc,\fd\colon\cP\to\rr_{\geq 0}$
satisfy~\eqref{e:hks-cond}.  Then, for all $\pi,\nu\in\cP$, we have:
\begin{equation}\label{e:refined}
\sum_{\al+\be\ts=\ts\pi} \. \fa(\al) \. \fb(\be) \, c^\nu_{\al\be} \ \ \le \ \sum_{\al+\be\ts=\ts\pi} \. \fc(\al) \. \fd(\be) \, c^\nu_{\al\be}\,,
\end{equation}
where both sums are over all pairs of partitions $\al,\be\in\cP$ such that $\al+\be=\pi$.
\end{thm}

\begin{proof}
Fix $n\ge \max\{\ell(\pi),\ell(\nu)\}$.
The pairs $(\al,\be)$ in~\eqref{e:refined} are the pairs $(x,\pi-x)$ with $x\in\cP(\pi)$.

We first use the decomposition into slices.
Let $\cGG=\cGG(\pi,\nu)$ and $q_\ga$\ts, $\ga\in\cGG$, be as in Proposition~\ref{p:skeps}.
By Proposition~\ref{p:skeps}\eqref{i:skep-sum}, the inequality~\eqref{e:refined} can be written as
\[
\sum_{\ga\in\cGG} \ \sum_{x\in\cP(\pi)} \. \fa(x) \. \fb(\pi-x) \. q_\ga(x) \ \ \le \ \sum_{\ga\in\cGG} \ \sum_{x\in\cP(\pi)} \. \fc(x) \. \fd(\pi-x) \. q_\ga(x).
\]
Therefore, it suffices to prove that for every $\ga\in\cGG$, we have:
\begin{equation}\label{e:refined-gamma}
\sum_{x\in\cP(\pi)} \. \fa(x) \. \fb(\pi-x) \. q_\ga(x) \ \ \le \ \sum_{x\in\cP(\pi)} \. \fc(x) \. \fd(\pi-x) \. q_\ga(x).
\end{equation}

We now apply the Reflection lemma (Lemma~\ref{l:reflection}) to each slice.
Fix $\ga\in\cGG$.  Let $A,B,C,D:\zz^n\to\rr_{\ge 0}$ be the functions which coincide with
$\fa,\fb,\fc,\fd$ on~$\cP_n$, and are equal to zero on $\zz^n\sm\cP_n$.
Similarly, let $q:\zz^n\to\rr_{\ge 0}$ be the function which coincides with $q_\ga$ on~$\cP(\pi)$, and is equal to zero elsewhere.
Then the two sides of~\eqref{e:refined-gamma} are the two sides of~\eqref{e:refl}, and
the three assumptions of the Reflection lemma hold for the following reasons:
\begin{itemize}
\item the assumption~\eqref{e:refl-1} is the assumption~\eqref{e:hks-cond}, since $T_\vp$ and~$U_\vp$ map partitions to partitions,
\item the assumption~\eqref{e:refl-2} is the $L$-log-concavity of the slice, Proposition~\ref{p:skeps}\eqref{i:skep-L},
\item the assumption~\eqref{e:refl-3} is the symmetry of the slice, Proposition~\ref{p:skeps}\eqref{i:skep-sym}, since
$A(x)\ts B(\pi-x)\ne 0$ implies that $x\in\cP(\pi)$, and similarly for $C$ and~$D$.
\end{itemize}
In the first two items, the left-hand side is zero unless both $x$ and~$y$ are in~$\cP_n$\ts, respectively in~$\cP(\pi)$.
Thus the Reflection lemma gives~\eqref{e:refined-gamma}.
\end{proof}

\smallskip

\subsection{Proofs of the main results}\label{ss:proof-main}
The theorems in the introduction now follow easily.

\begin{proof}[Proof of Theorem~\ref{t:main}]
By~\eqref{e:proof-coeff}, the inequality between the coefficients of $\fs_\nu$ on the two sides of~\eqref{e:hkss}
is the sum of the inequalities~\eqref{e:refined} over all partitions~$\pi$ of size~$|\nu|$.
\end{proof}

\begin{proof}[Proof of Theorems~\ref{t:KLS} and~\ref{t:ads}]
These are the special cases of Theorem~\ref{t:main}
for the admissible contractions in parts~(2) and~(1) of Example~\ref{ex:contractions}, respectively.
\end{proof}

\smallskip

There are many more admissible contractions: enough to reach every point of the set $\Pi(\la,\mu)$.
The following lemma is a variation on~\cite[Lemma~7.13]{Spe26}.

\smallskip

\begin{lemma}[{\rm Interpolation lemma}]\label{l:interpolation}
Let $\la,\mu,\la',\mu'\in\cP$ be such that $\la'+\mu'=\la+\mu$.  Then \ts $\la'\in\Pi(\la,\mu)$ \ts if and only if there is
an admissible contraction $\vp$ such that
\[
T_\vp(\la,\mu) \. = \. \la' \quad \text{and} \quad U_\vp(\la,\mu) \. = \. \mu'.
\]
\end{lemma}

\begin{proof}
The ``if'' direction is exactly Lemma~\ref{l:TU}\eqref{i:TU-Pi}.  For the ``only if'' direction, suppose that $\la'\in\Pi(\la,\mu)$.  Let
\[
r_i \. := \. \la_i-\mu_i \quad \text{and} \quad e_i \. := \. \la'_i-\mu'_i \quad \text{for all} \ \ i\ge 1.
\]
Since $\la'+\mu'=\la+\mu$, we have $\la'_i=\frac12(\la_i+\mu_i+e_i)$ and, in particular, $e_i\equiv r_i \pmod 2$.
As in the proof of Lemma~\ref{l:TU}\eqref{i:TU-Pi}, the inequalities~\eqref{e:interval} for $\nu=\la'$ are equivalent to
\begin{equation}\label{e:interp-Lip}
|e_i-e_j| \ \le \ |r_i-r_j| \qquad \text{for all} \ \ 1\le i<j<\infty.
\end{equation}
Define
\[
\vp(t) \ := \ \min_{i\ge 1} \. \bigl\{\ts e_i \ts + \ts |t-r_i|\ts\bigr\}, \qquad t\in\zz.
\]
Each function \ts $t\mapsto e_i+|t-r_i|$ \ts satisfies~\eqref{e:phi}, where the second condition follows from $e_i\equiv r_i\pmod 2$.
Hence so does their minimum~$\vp$.  We have $\vp(r_j)\le e_j$ by the definition, and
$\vp(r_j)\ge e_j$ by~\eqref{e:interp-Lip}.  Thus $\vp(r_j)=e_j$ for all $j\ge 1$.
Taking $j$ large enough gives $\vp(0)=0$. So $\vp$ is an admissible contraction.  Finally,
\[
T_\vp(\la,\mu)_i \ = \ \tfrac12\bigl(\la_i+\mu_i+\vp(r_i)\bigr) \ = \ \tfrac12\bigl(\la_i+\mu_i+e_i\bigr) \ = \ \la'_i\,,
\]
and thus \ts $U_\vp(\la,\mu)=\la+\mu-\la'=\mu'$.
\end{proof}

\smallskip

In other words, the pairs $(\la',\mu')$ in the Speyer inequality (Theorem~\ref{t:speyer}) are exactly the
pairs $\bigl(T_\vp(\la,\mu),U_\vp(\la,\mu)\bigr)$.

\begin{proof}[Proof of Theorem~\ref{t:speyer}]
Let $\la,\mu,\la',\mu'\in\cP$ be such that $\la'+\mu'=\la+\mu$ and $\la'\in\Pi(\la,\mu)$.
By the Interpolation lemma (Lemma~\ref{l:interpolation}), there is an admissible contraction~$\vp$ such that
$T_\vp(\la,\mu)=\la'$ and $U_\vp(\la,\mu)=\mu'$.
Let $\fa,\fb,\fc,\fd$ be the indicator functions of $\la,\mu,\la',\mu'$, respectively.
Thus Theorem~\ref{t:main} applies, and~\eqref{e:hkss} is the inequality~\eqref{e:speyer}.
\end{proof}

\smallskip

Note that the last proof is not a new proof of the Speyer inequality (Theorem~\ref{t:speyer}).
The proof of Theorem~\ref{t:main} uses the properties of skeps in Proposition~\ref{p:skeps},
which are due to Speyer~\cite{Spe26}.
In contrast, Theorem~\ref{t:KLS} is new, and Theorem~\ref{t:ads} was proved in~\cite{CCPS26} by a different argument.

\bigskip

\section{Stable Grothendieck polynomials}\label{s:groth}
In this section we prove the results on stable Grothendieck polynomials stated in~$\S$\ref{ss:intro-groth}. Beyond Theorem~\ref{t:main}, the only tools are the HKS inequality (Theorem~\ref{t:HKS})
and the Marginal lemma (Lemma~\ref{l:marginal}).
Let $\la\subseteq\mu$ be two partitions.  An \defn{increasing tableau} of skew shape $\mu/\la$ is a function
$Y:\mu/\la\to\nn_{\ge 1}$ which is strictly increasing in rows and down columns, and such that every entry in the $i$-th row
belongs to $\{1,\ldots,i-1\}$.
Denote by $\IT(\mu/\la)$ the set of such tableaux.  Let
\[
K(\la,\mu) \ := \ |\IT(\mu/\la)| \quad \text{if} \ \ \la\subseteq\mu\ts, \quad \text{and} \quad K(\la,\mu) \ := \ 0 \quad \text{otherwise}.
\]
The sign-normalized stable Grothendieck polynomials have the following expansion in Schur functions:
\begin{equation}\label{e:G-Schur}
\tG_\la \ = \ \sum_{\mu\in\cP} \. K(\la,\mu) \, \fs_\mu\,.
\end{equation}
This formula is due to Lenart~\cite{Len00}, see~\cite[$\S$2.5]{CCPS26}.  In this paper we use~\eqref{e:G-Schur} as the definition of~$\tG_\la$\ts.
Note that $K(\la,\la)=1$, so the lowest degree term of $\tG_\la$ is $\fs_\la$\ts.
Note also that the sum in~\eqref{e:G-Schur} is infinite; for example, \ts $\tG_{(1)}=\fs_{(1)}+\fs_{(1,1)}+\fs_{(1,1,1)}+\ldots$

The following theorem is the main result of this section.
It says that Theorem~\ref{t:main} holds for stable Grothendieck polynomials in place of Schur functions.

\smallskip

\begin{thm}[\textnormal{\defna{HKS inequality for stable Grothendieck polynomials}}]\label{t:HKSG}
Fix an admissible contraction $\vp$.  Suppose that $\fa,\fb,\fc,\fd\colon\cP\to\rr_{\geq 0}$ satisfy~\eqref{e:hks-cond}.
Then
\begin{equation}\label{e:HKSG}
	\biggl(\.\sum_{\al\in\cP}\fa(\al) \. \tG_\al\biggr)
	\biggl(\.\sum_{\al\in\cP}\fb(\al) \. \tG_\al\biggr)
	\ \leqslant_{\fs} \ \biggl(\.\sum_{\al\in\cP}\fc(\al) \. \tG_\al\biggr)
	\biggl(\.\sum_{\al\in\cP}\fd(\al) \. \tG_\alpha\biggr).
\end{equation}
\end{thm}

\smallskip

For the join and meet, Theorem~\ref{t:HKSG} is the ADG inequality in~\cite[Thm.~9.4]{CCPS26}.
It implies the three theorems in~$\S$\ref{ss:intro-groth}.

\begin{proof}[Proof of Theorems~\ref{t:groth-lc},~\ref{t:groth-lsm} and~\ref{t:groth-speyer}]
Theorem~\ref{t:groth-speyer} follows from Theorem~\ref{t:HKSG} in the same way as
Theorem~\ref{t:speyer} follows from Theorem~\ref{t:main}, see~$\S$\ref{ss:proof-main}.
\end{proof}

\smallskip

The proof of Theorem~\ref{t:HKSG} uses only one property of stable Grothendieck polynomials:
the coefficients $K(\la,\mu)$ in~\eqref{e:G-Schur} are $L$-log-concave as a function of the pair $(\la,\mu)$.
For this reason, we first present the argument in a general setting~($\S$\ref{ss:groth-framework}),
and then complete the proof of Theorem~\ref{t:HKSG}~($\S$\ref{ss:groth-arrays}).
In Section~\ref{s:dual}, the same framework is applied to dual stable Grothendieck polynomials.

\smallskip

\subsection{General framework}\label{ss:groth-framework}
Let $K:\cP\times\cP\to\rr_{\ge 0}$ be a function, which we call a \emph{kernel}.  It defines a family of Schur positive elements of~$\hLa$ by
\begin{equation}\label{e:kernel-family}
F_\la \ := \ \sum_{\mu\in\cP} \. K(\la,\mu) \, \fs_\mu\,, \qquad \la\in\cP.
\end{equation}
We say that the kernel is \emph{column-finite} if for every $\mu\in\cP$ there are finitely many $\la\in\cP$ with $K(\la,\mu)\ne 0$.

\smallskip

\begin{definition}\label{d:kernel}
We say that a kernel $K$ is \defnb{$L$-log-concave} if, for every admissible contraction~$\vp$ and all $\la,\mu,\nu,\rho\in\cP$, we have:
\begin{equation}\label{e:kernel-IT}
K(\la,\mu) \. K(\nu,\rho) \ \le \ K\bigl(T_\vp(\la,\nu),\ts T_\vp(\mu,\rho)\bigr) \. K\bigl(U_\vp(\la,\nu),\ts U_\vp(\mu,\rho)\bigr).
\end{equation}
\end{definition}

\smallskip

In other words, $K$ is $L$-log-concave as a function of the pair $(\la,\mu)$.
For example, the kernel with $K(\la,\la)=1$ and $K(\la,\mu)=0$ for $\la\ne\mu$ is $L$-log-concave, and gives $F_\la=\fs_\la$\ts.
The following theorem says that Theorem~\ref{t:main} holds with $F_\la$ in place of~$\fs_\la$ for every $L$-log-concave kernel.

\smallskip

\begin{thm}[\textnormal{\defna{kernel transfer}}]\label{t:kernel}
Let $K$ be an $L$-log-concave kernel, and let $F_\la$\ts, $\la\in\cP$, be defined by~\eqref{e:kernel-family}.
Fix an admissible contraction~$\vp$, and suppose that $\fa,\fb,\fc,\fd\colon\cP\to\rr_{\geq 0}$ satisfy~\eqref{e:hks-cond}.
Suppose also that the kernel $K$ is column-finite, or that the functions $\fa,\fb,\fc,\fd$ have finite support.  Then
\begin{equation}\label{e:kernel-HKS}
	\biggl(\.\sum_{\al\in\cP}\fa(\al) \. F_\al\biggr)
	\biggl(\.\sum_{\al\in\cP}\fb(\al) \. F_\al\biggr)
	\ \leqslant_{\fs} \ \biggl(\.\sum_{\al\in\cP}\fc(\al) \. F_\al\biggr)
	\biggl(\.\sum_{\al\in\cP}\fd(\al) \. F_\alpha\biggr).
\end{equation}
In particular, the function $\la\mapsto F_\la$ is $L$-log-concave in the Schur order:
for all $\la,\mu,\la',\mu'\in\cP$ such that $\la'+\mu'=\la+\mu$ and $\la'\in\Pi(\la,\mu)$, we have \ts
$F_\la \ts F_\mu \. \leqslant_{\fs} \. F_{\la'} \ts F_{\mu'}$\ts.
\end{thm}

\smallskip

Thus, to prove that a family of symmetric functions is $L$-log-concave in the Schur order, and satisfies the corresponding
four functions theorem, it is enough to verify the numerical inequality~\eqref{e:kernel-IT} for its coefficients in the Schur basis.
This is the application of local-to-global principle: no symmetric functions are involved in the assumption.

We now turn to the proof of Theorem~\ref{t:kernel}.
For a function $\fa:\cP\to\rr_{\ge 0}$\ts, let
\[
\fa^K(\mu) \ := \ \sum_{\la\in\cP} \. \fa(\la) \. K(\la,\mu), \qquad \mu\in\cP.
\]
These sums are finite if the kernel~$K$ is column-finite, or if the function~$\fa$ has finite support.
In both cases, we have:
\[
\sum_{\la\in\cP} \. \fa(\la) \. F_\la \ = \ \sum_{\mu\in\cP} \. \fa^K(\mu) \. \fs_\mu\ts.
\]
The following lemma is the key to the proof.  It says that if the functions $\fa,\fb,\fc,\fd$ satisfy
the assumption~\eqref{e:hks-cond} of Theorem~\ref{t:main}, then so do the functions $\fa^K,\fb^K,\fc^K,\fd^K$.

\smallskip

\begin{lemma}[{\rm Transfer lemma}]\label{l:transfer}
Let $\vp$ be an admissible contraction, and let $K$ be an $L$-log-concave kernel.
Suppose that $\fa,\fb,\fc,\fd\colon\cP\to\rr_{\geq 0}$ satisfy~\eqref{e:hks-cond}, and that for every $\mu\in\cP$ the sums
$\fa^K(\mu)$, $\fb^K(\mu)$, $\fc^K(\mu)$ and $\fd^K(\mu)$ have finitely many nonzero terms.
Then the functions $\fa^K,\fb^K,\fc^K,\fd^K$ also satisfy~\eqref{e:hks-cond}.
\end{lemma}

\begin{proof}
Fix $\mu,\rho\in\cP$.  We need to show that
\begin{equation}\label{e:transfer}
\fa^K(\mu) \. \fb^K(\rho) \ \le \ \fc^K\bigl(T_\vp(\mu,\rho)\bigr) \. \fd^K\bigl(U_\vp(\mu,\rho)\bigr).
\end{equation}
Fix $n\ge 1$ such that $\mu,\rho\in\cP_n$\ts, and such that $\la\in\cP_n$ for every partition~$\la$ which gives a nonzero term to one of the four sums in~\eqref{e:transfer}.
Define $f,g,h,k:\zz^n\to\rr_{\ge 0}$ by
\[
\aligned
f(x) \ & := \ \fa(x) \. K(x,\mu), & \qquad g(x) \ & := \ \fb(x) \. K(x,\rho), \\
h(x) \ & := \ \fc(x) \. K\bigl(x,T_\vp(\mu,\rho)\bigr), & \qquad k(x) \ & := \ \fd(x) \. K\bigl(x,U_\vp(\mu,\rho)\bigr)
\endaligned
\]
for $x\in\cP_n$\ts, and let all four functions be equal to zero on $\zz^n\sm\cP_n$\ts.
Then the sums of these four functions over~$\zz^n$ are equal to the four factors in~\eqref{e:transfer}.
For $x,y\in\cP_n$\ts, we have $T_\vp(x,y),\ts U_\vp(x,y)\in\cP_n$ by Lemma~\ref{l:TU},
and multiplying~\eqref{e:hks-cond} for the pair $(x,y)$ with~\eqref{e:kernel-IT} for the quadruple $(x,\mu,y,\rho)$ gives
\[
f(x) \. g(y) \ \le \ h\bigl(T_\vp(x,y)\bigr) \. k\bigl(U_\vp(x,y)\bigr).
\]
This inequality holds trivially if $x\notin\cP_n$ or $y\notin\cP_n$\ts.
Thus~\eqref{e:transfer} follows from the HKS inequality (Theorem~\ref{t:HKS}).
\end{proof}

\begin{proof}[Proof of Theorem~\ref{t:kernel}]
By the assumption, the four sums in~\eqref{e:kernel-HKS} are well defined, and are equal to
$\sum_{\mu} \fa^K(\mu) \ts \fs_\mu$, etc.
By the Transfer lemma (Lemma~\ref{l:transfer}), the functions $\fa^K,\fb^K,\fc^K,\fd^K$ satisfy~\eqref{e:hks-cond},
and~\eqref{e:kernel-HKS} follows from Theorem~\ref{t:main}.
For the second part, let $\vp$ be an admissible contraction given by the Interpolation lemma (Lemma~\ref{l:interpolation}), and let
$\fa,\fb,\fc,\fd$ be the indicator functions of $\la,\mu,\la',\mu'$, respectively, as in the proof of Theorem~\ref{t:speyer}.
\end{proof}

\smallskip

The Transfer lemma is a four functions version of the fact that $L$-log-concavity is preserved by taking marginals,
cf.~Lemma~\ref{l:marginal}.
The Marginal lemma itself gives a way to verify that a kernel is $L$-log-concave:
it suffices to realize $K(\la,\mu)$ as the number of integer points of an $L$-convex set,
in which some of the coordinates are prescribed by $\la$ and~$\mu$.
This is the same mechanism which gives the $L$-log-concavity of the slices in Proposition~\ref{p:skeps}.

\smallskip

\begin{lemma}[{\rm criterion}]\label{l:criterion}
Let $K$ be a kernel.  Suppose that for every $n\ge 1$ there are a finite set~$I$, an $L$-convex set $\cQ\subseteq\zz^{I}$,
and distinct elements $u_1,\ldots,u_n,v_1,\ldots,v_n\in I$, such that
the number $E(x,y)$ of points $p\in\cQ$ with $p_{u_i}=x_i$ and $p_{v_i}=y_i$ for all $i\in[n]$ is finite for all $x,y\in\zz^n$, and
\[
K(\la,\mu) \ = \ E(\la,\mu) \qquad \text{for all} \ \ \la,\mu\in\cP_n\ts.
\]
Then the kernel~$K$ is $L$-log-concave.
\end{lemma}

\begin{proof}
Let $\vp$ be an admissible contraction, and let $\la,\mu,\nu,\rho\in\cP$.
Fix $n$ such that these four partitions are in~$\cP_n$\ts.
Let $B:=\{u_1,\ldots,u_n,v_1,\ldots,v_n\}$, so that $\zz^B=\zz^n\times\zz^n$ and $E=E_\cQ$ in the notation of the Marginal lemma (Lemma~\ref{l:marginal}).
Since the operations act coordinatewise, the inequality~\eqref{e:marginal} for the points $(\la,\mu)$ and $(\nu,\rho)$ of~$\zz^B$
is the inequality~\eqref{e:kernel-IT}.
\end{proof}

\smallskip

\subsection{Proof of Theorem~\ref{t:HKSG}}\label{ss:groth-arrays}
By~\eqref{e:G-Schur}, $\tG_\la$ are the family~\eqref{e:kernel-family} for the kernel $K(\la,\mu)=|\IT(\mu/\la)|$.
This kernel is column-finite, since $K(\la,\mu)=0$ unless $\la\subseteq\mu$.
By Theorem~\ref{t:kernel}, it remains to prove that the kernel is $L$-log-concave.
To do this, we record every increasing tableaux as the integer points of an $L$-convex set, and apply Lemma~\ref{l:criterion}.

Fix $n\ge 1$, and let
\[
I_n \ := \ \bigl\{(i,m)\in\nn^2 \ : \ 1\le i\le n, \ 0\le m\le i\bigr\}.
\]
For $\la,\mu\in\cP_n$\ts, denote by $\cAr_n(\la,\mu)$ the set of integer arrays $p=(p_{i,m})\in\zz^{I_n}$ which satisfy:
\begin{itemize}
\item[(A1)] $p_{i,0}=\la_i$ \ts and \ts $p_{i,i}=\mu_i$\ts, \ts for all $1\le i\le n$,
\item[(A2)] $0\le p_{i,m}-p_{i,m-1}\le 1$ \ts for all $1\le m\le i-1$, \ts and \ts $p_{i,i}=p_{i,i-1}$\ts, \ts for all $1\le i\le n$,
\item[(A3)] $p_{i+1,m}\le p_{i,m-1}$\ts, \ts for all $1\le i\le n-1$ and $1\le m\le i-1$.
\end{itemize}

\smallskip

\begin{lemma}\label{l:arrays-IT}
For all $\la,\mu\in\cP_n$\ts, we have \ts $|\cAr_n(\la,\mu)|=K(\la,\mu)$.
\end{lemma}

\begin{proof}
Both numbers are zero unless $\la\subseteq\mu$, so let $\la\subseteq\mu$.
Fix $Y\in\IT(\mu/\la)$.  For $(i,m)\in I_n$\ts, let
\[
p_{i,m} \ := \ \la_i \. + \. \#\bigl\{\ts j \ : \ \la_i<j\le\mu_i\ts, \ \ Y(i,j)\le m \ts\bigr\}.
\]
The rows of~$Y$ are increasing, so in the $i$-th row the cells with entries at most~$m$ are on the left.
Thus $p_{i,m}$ is the right end of the cells of~$\la$ together with these cells.  In other words,
\begin{equation}\label{e:array-key}
Y(i,j)\le m \quad \Longleftrightarrow \quad j\le p_{i,m} \qquad \text{for all} \ \ \la_i<j\le\mu_i\ts.
\end{equation}
We now verify the three conditions one by one.
\begin{itemize}
\item[(A1)] No entry of~$Y$ is at most~$0$, and all entries in the $i$-th row are at most~$i$.
Thus $p_{i,0}=\la_i$ and $p_{i,i}=\mu_i$\ts.
\item[(A2)] The difference $p_{i,m}-p_{i,m-1}$ is the number of entries equal to~$m$ in the $i$-th row.
It is $0$ or~$1$, since the rows are strictly increasing.
It is~$0$ for $m=i$, since $i$ is not an entry of the $i$-th row.
\item[(A3)] The columns of~$Y$ are strictly increasing.
This means that if a cell $(i+1,j)$ has an entry at most~$m$, then the cell $(i,j)$ above it is in~$\la$ or has an entry at most~$m-1$.
By~\eqref{e:array-key}, the first condition is $j\le p_{i+1,m}$ and the second is $j\le p_{i,m-1}$\ts.
Thus the columns are strictly increasing if and only if $p_{i+1,m}\le p_{i,m-1}$ for all $1\le m\le i$.
For $m=i$, this inequality is $\mu_{i+1}\le\mu_i$ by~(A1) and~(A2), so it always holds.
This is why~(A3) is stated only for $m\le i-1$.
\end{itemize}
Conversely, let $p\in\cAr_n(\la,\mu)$.  For $\la_i<j\le\mu_i$\ts, let \ts $Y(i,j):=\min\{m \, : \, p_{i,m}\ge j\}$.
By~(A1) and~(A2), the $i$-th row of~$p$ is weakly increasing from $p_{i,0}=\la_i$ to $p_{i,i-1}=\mu_i$\ts.
Thus $Y(i,j)$ is well defined, belongs to $\{1,\ldots,i-1\}$, and satisfies~\eqref{e:array-key}.
By~\eqref{e:array-key}, the two maps are inverse to each other.
\end{proof}

\smallskip

\begin{ex}\label{ex:array}
Let $n=4$, $\la=(2,1,1,0)$ and $\mu=(2,2,2,2)$.
Here is an increasing tableau $Y\in\IT(\mu/\la)$ and the corresponding array $p\in\cAr_4(\la,\mu)$, where the cells of~$\la$ are shaded:
\[
\tableauarray{1/1,1/2,2/1,3/1}{2/2/1,3/2/2,4/1/1,4/2/3}{{2,2},{1,2,2},{1,1,2,2},{0,1,1,2,2}}
\]
The first and the last entry in the $i$-th row of~$p$ are $\la_i$ and~$\mu_i$\ts.
We have $p_{i,m}=p_{i,m-1}+1$ if $m$ is an entry in the $i$-th row of~$Y$, and $p_{i,m}=p_{i,m-1}$ otherwise.
\end{ex}

\smallskip

\begin{proof}[Proof of Theorem~\ref{t:HKSG}]
(A2) and (A3) are exactly of the form~\eqref{e:L-convex}, so they define an $L$-convex set $\cQ\subseteq\zz^{I_n}$.
By~(A2), this set has finitely many points with given entries~$p_{i,0}$\ts.
By~(A1) and Lemma~\ref{l:arrays-IT}, for all $\la,\mu\in\cP_n$ the number $K(\la,\mu)$ is the number of points of~$\cQ$ with
$p_{i,0}=\la_i$ and $p_{i,i}=\mu_i$ for all $i\in[n]$.
Thus the kernel~$K$ is $L$-log-concave by Lemma~\ref{l:criterion}. So the result follows from Theorem~\ref{t:kernel}.
\end{proof}

\bigskip

\section{Dual stable Grothendieck polynomials}\label{s:dual}

We now apply the framework of~$\S$\ref{ss:groth-framework} to dual stable Grothendieck polynomials.
The argument is the same as in Section~\ref{s:groth}, with one difference:
the Schur functions in~$\tG_\la$ are indexed by partitions which contain~$\la$,
while the Schur functions in~$\dG_\la$ are indexed by partitions contained in~$\la$.
As a result, the kernel is no longer column-finite, and the four functions have to be of finite support.

\subsection{Definition and the main result}\label{ss:dual-def}
Let $\mu\subseteq\la$ be two partitions.  An \defn{elegant filling} of skew shape $\la/\mu$ is a function
$Y:\la/\mu\to\nn_{\ge 1}$ which is weakly increasing in rows and strictly increasing down columns, and such that every entry in the $i$-th row
belongs to $\{1,\ldots,i-1\}$, see~\cite{LP07} and~\cite[$\S$2.6]{CCPS26}.
Denote by $\EF(\la/\mu)$ the set of such fillings.  Let
\[
\Kd(\la,\mu) \ := \ |\EF(\la/\mu)| \quad \text{if} \ \ \mu\subseteq\la\ts, \quad \text{and} \quad \Kd(\la,\mu) \ := \ 0 \quad \text{otherwise}.
\]
The \defn{dual stable Grothendieck polynomial} is the symmetric function
\begin{equation}\label{e:dG-Schur}
\dG_\la \ := \ \sum_{\mu\in\cP} \. \Kd(\la,\mu) \, \fs_\mu\,.
\end{equation}
These symmetric functions were introduced by Lam and Pylyavskyy, who proved the expansion~\eqref{e:dG-Schur} in~\cite[Thm.~9.8]{LP07}.
They form a basis of~$\Lambda$ which is dual to the stable Grothendieck polynomials $\fG_\la$ with respect to the Hall inner product~\cite[Thm.~9.15]{LP07}.
Note that $\Kd(\la,\la)=1$, so the highest degree term of $\dG_\la$ is~$\fs_\la$\ts.

The following theorem is the analogue of Theorem~\ref{t:HKSG}.

\smallskip

\begin{thm}[\textnormal{\defna{HKS inequality for dual stable Grothendieck polynomials}}]\label{t:HKSdG}
Fix an admissible contraction $\vp$.  Suppose that $\fa,\fb,\fc,\fd\colon\cP\to\rr_{\geq 0}$ are functions with finite support which satisfy~\eqref{e:hks-cond}.
Then
\begin{equation}\label{e:HKSdG}
	\biggl(\.\sum_{\al\in\cP}\fa(\al) \. \dG_\al\biggr)
	\biggl(\.\sum_{\al\in\cP}\fb(\al) \. \dG_\al\biggr)
	\ \leqslant_{\fs} \ \biggl(\.\sum_{\al\in\cP}\fc(\al) \. \dG_\al\biggr)
	\biggl(\.\sum_{\al\in\cP}\fd(\al) \. \dG_\alpha\biggr).
\end{equation}
\end{thm}

\smallskip

\begin{proof}[Proof of Theorem~\ref{t:dual-speyer}]
The theorem follows from Theorem~\ref{t:HKSdG} in the same way as
Theorem~\ref{t:speyer} follows from Theorem~\ref{t:main}, see~$\S$\ref{ss:proof-main}.
\end{proof}

\smallskip

\subsection{Proof of Theorem~\ref{t:HKSdG}}\label{ss:dual-arrays}
By~\eqref{e:dG-Schur}, the polynomials $\dG_\la$ are the family~\eqref{e:kernel-family} for the kernel~$\Kd$.
By Theorem~\ref{t:kernel} for functions with finite support, it remains to prove that this kernel is $L$-log-concave.
We use the same encoding as in~$\S$\ref{ss:groth-arrays}.
For $\la,\mu\in\cP_n$\ts, denote by $\cAr^\ast_n(\la,\mu)$ the set of integer arrays $p=(p_{i,m})\in\zz^{I_n}$ which satisfy:
\begin{itemize}
\item[(A1$^\ast$)] $p_{i,0}=\mu_i$ \ts and \ts $p_{i,i}=\la_i$\ts, \ts for all $1\le i\le n$,
\item[(A2$^\ast$)] $p_{i,m}-p_{i,m-1}\ge 0$ \ts for all $1\le m\le i-1$, \ts and \ts $p_{i,i}=p_{i,i-1}$\ts, \ts for all $1\le i\le n$,
\item[(A3)] $p_{i+1,m}\le p_{i,m-1}$\ts, \ts for all $1\le i\le n-1$ and $1\le m\le i-1$.
\end{itemize}
The differences with the conditions in~$\S$\ref{ss:groth-arrays} are that the roles of $\la$ and~$\mu$ are interchanged, and that
there is no upper bound in~(A2$^\ast$), since several cells in a row can have the same entry.

\smallskip

\begin{lemma}\label{l:arrays-EF}
For all $\la,\mu\in\cP_n$\ts, we have \ts $|\cAr^\ast_n(\la,\mu)|=\Kd(\la,\mu)$.
\end{lemma}

\begin{proof}
The proof is the same as for Lemma~\ref{l:arrays-IT}, with the roles of $\la$ and~$\mu$ interchanged.
Here the array which corresponds to an elegant filling $Y\in\EF(\la/\mu)$ is given by
\[
p_{i,m} \ := \ \mu_i \. + \. \#\bigl\{\ts j \ : \ \mu_i<j\le\la_i\ts, \ \ Y(i,j)\le m \ts\bigr\},
\]
and the equivalence~\eqref{e:array-key} holds for all $\mu_i<j\le\la_i$\ts.
\end{proof}

\smallskip

\begin{proof}[Proof of Theorem~\ref{t:HKSdG}]
The conditions (A2$^\ast$) and (A3) are of the form~\eqref{e:L-convex}, so they define an $L$-convex set $\cQ\subseteq\zz^{I_n}$.
By~(A2$^\ast$), all entries in the $i$-th row of an array in~$\cQ$ are between $p_{i,0}$ and~$p_{i,i}$,
so this set has finitely many points with given entries $p_{i,0}$ and~$p_{i,i}$\ts.
By~(A1$^\ast$) and Lemma~\ref{l:arrays-EF}, for all $\la,\mu\in\cP_n$ the number $\Kd(\la,\mu)$ is the number of points of~$\cQ$ with
$p_{i,i}=\la_i$ and $p_{i,0}=\mu_i$ for all $i\in[n]$.
Thus the kernel~$\Kd$ is $L$-log-concave by Lemma~\ref{l:criterion}, and the result follows from Theorem~\ref{t:kernel}.
\end{proof}

\bigskip

\section{Final remarks}\label{s:finrem}

\subsection{Skew shapes}\label{ss:finrem-skew}
Both the ADS inequality and the Speyer inequality have versions for skew Schur functions,
see~\cite[Thm.~1.7]{CCPS26} and~\cite[Thm.~1.2]{LN26}, respectively.
Le and Nguyen~\cite{LN26} introduced \emph{skew skeps}, which generalize skeps and compute the coefficients of the Schur functions
in the products $\fs_{\la/\mu}\ts\fs_{\nu/\rho}$ of skew Schur functions \cite[Thm.~2.18]{LN26}.
Our proof of Theorem~\ref{t:main} uses skeps only through Proposition~\ref{p:skeps}.
Skew skeps keep all three properties in Proposition~\ref{p:skeps}: the decomposition into slices, the symmetry of the slices,
and their $L$-log-concavity, now as functions of the pair $(\la,\mu)$.
Thus they can be used in place of Proposition~\ref{p:skeps}.
The argument of Section~\ref{s:proof} then gives a version of Theorem~\ref{t:main} for skew Schur functions,
where the operations $T_\vp$ and $U_\vp$ act on the pairs $(\la,\mu)$.
This is a four functions version of the skew Schur log-concavity in~\cite[Thm.~1.2]{LN26}, cf.\ also the skew ADS inequality~\cite[Thm.~1.7]{CCPS26}.

\smallskip

\subsection{Grothendieck positivity}\label{ss:finrem-Gpos}
For stable Grothendieck polynomials there is a finer notion of positivity than Schur positivity.
Buch~\cite{Buch02} proved that the product $\tG_\la \ts \tG_\mu$ is a finite linear combination of the functions~$\tG_\nu$ with nonnegative integer coefficients,
the $K$-theoretic Littlewood--Richardson coefficients.
For $P,Q\in\hLa$, write $P\leqslant_{\tG}Q$ if $(Q-P)$ is a linear combination of the functions $\tG_\nu$ with nonnegative coefficients, possibly infinite.
Since every $\tG_\nu$ is Schur positive, this is a stronger property than $P\leqslant_{\fs}Q$.
We call $\leqslant_{\tG}$ the \emph{Grothendieck order}.
In this order, the inequality for the join and meet,
\[
\tG_\la \. \tG_\mu \ \leqslant_{\tG} \ \tG_{\la\vee\mu} \. \tG_{\la\wedge\mu} \qquad \text{for all} \ \ \la,\mu\in\cP,
\]
was conjectured by Thomas and Yong, see~\cite[Conj.~9.2]{TY09} and~\cite[Conj.~1.9]{CCPS26}.
It was recently proved by Guo, Kang, Liu and Xiong~\cite{GKLX26}, using the geometric Satake equivalence.
We conjecture that:

\smallskip

\begin{conj}[\textnormal{\defna{$L$-log-concavity in the Grothendieck order}}]\label{conj:Gpos}
Let $\la,\mu,\la',\mu'\in\cP$ be such that $\la+\mu=\la'+\mu'$ and $\la',\mu'\in\Pi(\la,\mu)$.  Then
\[
\tG_\la \. \tG_\mu \ \leqslant_{\tG} \ \tG_{\la'} \. \tG_{\mu'}\..
\]
\end{conj}

\smallskip

By Theorem~\ref{t:groth-speyer}, the difference in the conjecture is Schur positive.
The proof of that theorem does not extend to the Grothendieck order.
At the same time, the proof of Theorem~\ref{t:main} suggests a different approach.
Throughout, Schur functions enter that proof only through Proposition~\ref{p:skeps}:
for fixed $\pi$ and~$\nu$, the structure constants $c^\nu_{\la,\ts\pi-\la}$ are sums of slices,
which are symmetric and $L$-log-concave.
The same argument applies to every basis whose structure constants have this property.

\smallskip

\begin{question}\label{q:connector}
Is there a combinatorial model for the $K$-theoretic Littlewood--Richardson coefficients, which has a symmetry
and an $L$-convex structure as in Proposition~\ref{p:skeps}?
\end{question}

\smallskip

A positive answer would give more than Conjecture~\ref{conj:Gpos}.
By the argument of Section~\ref{s:proof}, it would imply a four functions theorem for stable Grothendieck polynomials in the Grothendieck order,
i.e.\ Theorem~\ref{t:HKSG} with $\leqslant_{\tG}$ in place of~$\leqslant_{\fs}$\ts.
Conjecture~\ref{conj:Gpos} is the case of indicator functions.
There are several combinatorial rules for the $K$-theoretic Littlewood--Richardson coefficients, see e.g.~\cite{Buch02,TY09}.
We do not know if any of them can be arranged in slices in this way.

One can ask the same question for other families:
for other bases of symmetric functions with nonnegative structure constants,
and for the Schubert bases in the cohomology and the $K$-theory of flag varieties, cf.\ the conjectures in~\cite{GKL26}.

Let us emphasize that these questions are not asked for the sake of generality.
To our knowledge, the join and meet is the only case of Conjecture~\ref{conj:Gpos} which has been proved, and the proof in~\cite{GKLX26} is geometric.
Given a model as in Question~\ref{q:connector}, inequalities in the Grothendieck order would follow exactly as in Theorem~\ref{t:main}.
As we explained in~$\S$\ref{ss:skeps-L}, it is the combination of the two properties which makes skeps work:
the symmetry is of algebraic nature, while the $L$-convexity is what the scalar inequalities of Section~\ref{s:four} need.
A model of this kind is a bridge. Over this bridge, the methods of correlation inequalities are carried to the positivity problems of algebraic combinatorics.
At the moment, skeps and skew skeps are the only such bridges that we know.

\smallskip

\subsection{\texorpdfstring{$L$}{L}-convexity versus \texorpdfstring{$M$}{M}-convexity}\label{ss:finrem-LM}
At the end, We conclude with a broader question.
In discrete convex analysis, the notion of a convex function splits into two: the \emph{$L$-convex} and the \emph{$M$-convex} functions, see~\cite{Mur03}.
All inequalities in this paper are on the $L$-side:
this is the nature of the sets $\Pi(\la,\mu)$, of the slices in Proposition~\ref{p:skeps}, and of the kernels in Sections~\ref{s:groth} and~\ref{s:dual}.

On the $M$-side, algebraic combinatorics already has a mature theory.
Br\"and\'en and Huh~\cite{BH20} introduced \emph{Lorentzian polynomials}, which give a unified approach to log-concavity on $M$-convex sets.
The support of a Lorentzian polynomial is an $M$-convex set, and
a finite subset of~$\nn^n$ is $M$-convex if and only if its exponential generating polynomial is Lorentzian, see~\cite[Thm.~3.10]{BH20}.
Huh, Matherne, M\'esz\'aros and St.~Dizier~\cite[Thm.~3]{HMMS22} proved that the normalized Schur polynomials
\[
\sum_{\mu} \, K_{\la\mu} \, \frac{x_1^{\mu_1}\cdots \ts x_n^{\mu_n}}{\mu_1!\ts\cdots\ts\mu_n!}
\]
are Lorentzian, where the sum is over $\mu\in\nn^n$ and $K_{\la\mu}$ are the Kostka numbers.
In particular, the Kostka numbers are log-concave in~$\mu$ along the root directions~\cite[Thm.~2]{HMMS22}.

This suggests the following two problems.
First, it would be interesting to find a unifying theory on the $L$-side, in the same way as Lorentzian polynomials
give a unifying theory on the $M$-side.
Such a theory should explain the $L$-convexity behind various families of symmetric functions in algebraic combinatorics.
In particular, it should include both the results of this paper and the Grothendieck positivity (Conjecture~\ref{conj:Gpos}).
We are not aware of such a theory.

Second, it is natural to ask how such a theory would be related to Lorentzian polynomials.
Recall that for scalar functions, the two sides are related by a theorem of Murota:
the $L$-convex and the $M$-convex functions are conjugate to each other under the discrete Legendre--Fenchel transform,
see~\cite[Ch.~8]{Mur03}.
Can this conjugacy be lifted to the level of symmetric functions?
For example, is there a transform which relates Theorem~\ref{t:speyer} and the theorem of~\cite{HMMS22} above?

\vskip.6cm

\subsection*{Acknowledgements}
The author is very grateful to Swee Hong Chan and Siddhartha Sahi for their guidance and helpful discussions.
The author is also grateful to Anders Buch for meaningful discussions and for answering questions regarding Grothendieck polynomials.

The author is grateful to the Office of the Executive Dean of the School of Arts and Sciences
at Rutgers University, and to the donors who support the Wading In: SAS Summer Research Mentoring Program.
The program's support allowed the author to devote the summer fully to research.

\smallskip

\subsection*{Use of AI}
AI was used in this paper in the following ways.
This project started with an alternate proof of the ADS inequality (Theorem~\ref{t:ads}),
which the author found without the help of AI. The idea is combining the multivariate
Ahlswede--Daykin inequality of Chan and Pak~\cite[Thm~6.1]{CP23} with Speyer's skeps.
The author then asked whether the same approach proves the KLS inequality
(Theorem~\ref{t:KLS}). This requires a multivariate refinement of the Klartag--Lehec inequality,
which was proved with the help of AI (GPT-5.5). The author worked through this proof and simplified it. The author then realized that the key is not a multivariate version of a four
functions theorem, but the refinement of the inequality that comes from the
properties of the pairs, which are simplified to the properties of
admissible contractions in this paper. This led the author to state and prove the Reflection lemma
(Lemma~\ref{l:reflection}) and to extend it to this setting, both without the help
of AI. No AI was used for any other mathematical content
in the paper.

The structure and the main text of the paper are the author's own work. Claude Opus~5.5/5.6
was used for language editing, for preparing figures, and for help with citations.
The author takes full responsibility for
the content of the paper.

\vskip.5cm

\noindent
{\footnotesize
\textsc{Department of Mathematics, Rutgers University, Piscataway, NJ 08854.}\\
\emph{Email address}: \texttt{jl4069@scarletmail.rutgers.edu}
}


\vskip.9cm

{\footnotesize


\begin{thebibliography}{abcdefgh1}


\bibitem[AD78]{AD78}
Rudolf~Ahlswede and David~E.~Daykin,
An inequality for the weights of two families of sets,
their unions and intersections,
\emph{Z.~Wahrsch.\ Verw.\ Gebiete}~\textbf{43} (1978), 183--185.


\bibitem[AS16]{AS16}
Noga~Alon and Joel~H.~Spencer,
\emph{The probabilistic method} (Fourth ed.),
John Wiley, Hoboken, NJ, 2016, 375~pp.


\bibitem[BH20]{BH20}
Petter~Br\"and\'en and June~Huh,
Lorentzian polynomials,
\emph{Ann.\ of Math.}~\textbf{192} (2020), 821--891.


\bibitem[Buch02]{Buch02}
Anders~S.~Buch,
A Littlewood--Richardson rule for the $K$-theory of Grassmannians,
\emph{Acta Math.}~\textbf{189} (2002), 37--78.


\bibitem[CCPS26]{CCPS26}
Swee~Hong~Chan, Hong~Chen, Igor~Pak and Daniel~Soskin,
Correlation inequalities for Schur positivity,
preprint (2026), 41~pp.; \ts \href{https://arxiv.org/abs/2606.06688}{{\tt arXiv:2606.06688}}.


\bibitem[CP23]{CP23}
Swee~Hong~Chan and Igor~Pak,
Multivariate correlation inequalities for $P$-partitions,
\emph{Pacific J.\ Math.}~\textbf{323} (2023), 223--252.


\bibitem[DP07]{DP07}
Galyna~Dobrovolska and Pavlo~Pylyavskyy,
On products of \ts $\mathfrak{sl}_n$ characters and support containment,
\emph{J.~Algebra}~\textbf{316} (2007), 706--714.


\bibitem[FKG71]{FKG71}
Cornelius~M.~Fortuin, Pieter~W.~Kasteleyn and Jean~Ginibre,
Correlation inequalities on some partially ordered sets,
\emph{Comm.\ Math.\ Phys.}~\textbf{22} (1971), 89--103.


\bibitem[Gar02]{Gar02}
Richard~J.~Gardner,
The Brunn--Minkowski inequality,
\emph{Bull.\ Amer.\ Math.\ Soc.}~\textbf{39} (2002), 355--405.


\bibitem[GRST21]{GRST21}
Nathael~Gozlan, Cyril~Roberto, Paul-Marie~Samson and Prasad~Tetali,
Transport proofs of some discrete variants of the Pr\'ekopa--Leindler inequality,
\emph{Ann.\ Sc.\ Norm.\ Super.\ Pisa Cl.\ Sci.}~\textbf{22} (2021), 1207--1232.


\bibitem[GKL26]{GKL26}
Peter~L.~Guo, Mingyang~Kang and Jiaji~Liu,
A Lam--Postnikov--Pylyavskyy inequality for hybrid Grothendieck polynomials,
preprint (2026); \ts \href{https://arxiv.org/abs/2607.03116}{{\tt arXiv:2607.03116}}.


\bibitem[GKLX26]{GKLX26}
Peter~L.~Guo, Mingyang~Kang, Jiaji~Liu and Rui~Xiong,
A proof of the Grothendieck join--meet positivity,
preprint (2026), 20~pp.; \ts \href{https://arxiv.org/abs/2610.34607}{{\tt arXiv:2610.34607}}.


\bibitem[HKS21]{HKS}
Diana~Halikias,  Bo'az~Klartag and Boaz~A.~Slomka,
Discrete variants of Brunn--Minkowski type inequalities,
\emph{Ann.\ Fac.\ Sci.\ Toulouse Math.} \textbf{30} (2021), 267--279.


\bibitem[Har60]{Har60}
Theodore~E.~Harris,
A lower bound for the critical probability in a certain percolation process,
\emph{Math.\ Proc.\ Camb.\ Philos.\ Soc.}~\textbf{56} (1960), 13--20.


\bibitem[HK06]{HK06}
Andr\'e~Henriques and Joel~Kamnitzer,
The octahedron recurrence and $\mathfrak{gl}_n$ crystals,
\emph{Adv.\ Math.}~\textbf{206} (2006), 211--249.


\bibitem[Hol74]{Hol74}
Richard~Holley,
Remarks on the FKG inequalities,
\emph{Comm.\ Math.\ Phys.}~\textbf{36} (1974), 227--231.


\bibitem[HMMS22]{HMMS22}
June~Huh, Jacob~P.~Matherne, Karola~M\'esz\'aros and Avery~St.~Dizier,
Logarithmic concavity of Schur and related polynomials,
\emph{Trans.\ Amer.\ Math.\ Soc.}~\textbf{375} (2022), 4411--4427.


\bibitem[KL19]{KL}
Bo'az~Klartag and Joseph~Lehec,
Poisson processes and a log-concave Bernstein theorem,
\emph{Stud.\ Math.} \textbf{247} (2019), 85--107.


\bibitem[Kle66]{Kle66}
Daniel~J.~Kleitman,
Families of non-disjoint subsets,
\emph{J.~Combin.\ Theory}~\textbf{1} (1966), 153--155.


\bibitem[KT99]{KT99}
Allen~Knutson and Terence~Tao,
The honeycomb model of $\GL_n(\cc)$ tensor products I: Proof of the saturation conjecture,
\emph{J.~Amer.\ Math.\ Soc.}~\textbf{12} (1999), 1055--1090.


\bibitem[LPP07]{LPP07}
Thomas~Lam, Alexander~Postnikov and Pavlo~Pylyavskyy,
Schur positivity and Schur log-concavity,
\emph{Amer.\ J.~Math.} \textbf{129} (2007), 1611--1622.


\bibitem[LP07a]{LP07}
Thomas~Lam and Pavlo~Pylyavskyy,
Combinatorial Hopf algebras and $K$-homology of Grassmanians,
\emph{Int.\ Math.\ Res.\ Not.}~\textbf{2007} (2007), Art.~rnm125, 48~pp.


\bibitem[LP07b]{LP07b}
Thomas~Lam and Pavlo~Pylyavskyy,
Cell transfer and monomial positivity,
\emph{J.~Algebraic Combin.}~\textbf{26} (2007), 209--224.


\bibitem[LN26]{LN26}
Tuong~Le and Son~Nguyen,
Skew hives, skew skeps, skew Schur log-concavity,
preprint (2026), 26~pp.; \ts \href{https://arxiv.org/abs/2608.13544}{{\tt arXiv:2608.13544}}.


\bibitem[Lei72]{Lei72}
L\'aszl\'o~Leindler,
On a certain converse of H\"older's inequality~II,
\emph{Acta Sci.\ Math.\ (Szeged)}~\textbf{33} (1972), 217--223.


\bibitem[Len00]{Len00}
Cristian~Lenart,
Combinatorial aspects of the $K$-theory of Grassmannians,
\emph{Ann.\ Comb.}~\textbf{4} (2000), 67--82.


\bibitem[Mih24]{Mih24}
Leonardo~C.~Mihalcea,
Log-concave inequalities, unpublished manuscript (Fall 2024).


\bibitem[Mur03]{Mur03}
Kazuo~Murota,
\emph{Discrete convex analysis},
SIAM, Philadelphia, PA, 2003, 389~pp.


\bibitem[Oko97]{Oko97}
Andrei~Okounkov,
Log-concavity of multiplicities with application to characters of~$U(\infty)$,
\emph{Adv.\  Math.} \textbf{127} (1997), 258--282.


\bibitem[Pr\'e73]{Pre73}
Andr\'as~Pr\'ekopa,
On logarithmic concave measures and functions,
\emph{Acta Sci.\ Math.\ (Szeged)}~\textbf{34} (1973), 335--343.


\bibitem[Spe26]{Spe26}
David~E~Speyer,
$L$-log-concavity and a proof of the conjecture of Lam, Postnikov and Pylyavskyy,
preprint (2026), 27~pp.; \ts \href{https://arxiv.org/abs/2601.05007v2}{{\tt arXiv:2601.05007v2}}.


\bibitem[Sta99]{Sta99}
Richard~P.~Stanley,
\emph{Enumerative Combinatorics}, vol.~2,
Cambridge Univ.\ Press, Cambridge, UK, 1999.


\bibitem[TY09]{TY09}
Hugh~Thomas and Alexander~Yong,
A jeu de taquin theory for increasing tableaux, with applications to $K$-theoretic Schubert calculus,
\emph{Algebra Number Theory}~\textbf{3} (2009), 121--148.


\vskip.7cm
\end{thebibliography}
}
\end{document}